\documentclass[12pt]{amsart}
\usepackage{amssymb}
\usepackage{amsmath}
\usepackage{enumitem}
\usepackage{fullpage}
\usepackage{xcolor}
\usepackage[unicode,hypertexnames=false]{hyperref}
\hypersetup{colorlinks=true,linkcolor=blue!60!black,citecolor=blue!60!black,urlcolor=blue!60!black}
\allowdisplaybreaks
\newtheorem{thm}{Theorem}[section]
\newtheorem{prop}[thm]{Proposition}
\newtheorem{cor}[thm]{Corollary}
\newtheorem{lem}[thm]{Lemma}
\newtheorem{rem}[thm]{Remark}
\newtheorem{defn}[thm]{Definition}
\newtheorem{nota}[thm]{Notation}
\newtheorem{conj}[thm]{Conjecture}
\newtheorem{Exa}[thm]{Example}
\newtheorem{conv}[thm]{Convention}

\numberwithin{equation}{section}

\newcommand{\C}{\mathbb{C}}
\newcommand{\N}{\mathbb{N}}
\newcommand{\Z}{\mathbb{Z}}
\newcommand{\res}{\mbox{\rm Res}}
\newcommand{\Res}{\mbox{\rm Res}}
\newcommand{\Span}{\mbox{\rm Span}}
\newcommand{\End}{\mbox{\rm End}}
\newcommand{\Hom}{\mbox{\rm Hom}}
\newcommand{\wt}{\mathrm{wt} \, }

\begin{document}
\title[Generators and relations for $O_n^\circ(V)$]
{On generators and relations for \(O_n^\circ(V)\) in higher-level Zhu
	algebras}

\author{Nathan Vander Werf}
\address{Department of Mathematics and Statistics, University of Nebraska at Kearney, Kearney, NE 68849}
\email{vanderwerfnp@unk.edu}
\urladdr{\href{https://orcid.org/0009-0007-7374-9345}{https://orcid.org/0009-0007-7374-9345}}


\date{November 29, 2026}


\begin{abstract}
We study the circle-relation subspace \(O_n^\circ(V)\) in the defining
relations of the level-\(n\) Zhu algebra of a vertex operator algebra
\(V\). For homogeneous \(u\), the residue relations attached to \(u\)
express every deep mode \(u_{-2n-2-m}\), \(m\ge0\), through the retained
modes \(u_j\), \(j\ge-2n-1\), by an explicit recursion valid in all weight
regimes. We encode this recursion in a left truncated field \(Y_L\) and
prove the leftmost-replacement, derivative, commutator and one-step
identities that expand the field of a regular vacuum word into an ordered
product of truncated fields plus one correction term for each position.

For a finite homogeneous set \(S\) we define the subspaces
\(O_n^\circ(N,S,V)\) of relations attached to words of length at most \(N\)
and their plus subspaces. We prove that each correction residue of a word
of length \(N\) lies separately in the plus subspace, and that the first
correction vanishes identically; this holds at every level. These
results are the framework for the finite-length theorem
\(O_n^\circ(V)=O_n^\circ(n+1,S,V)\) under an auxiliary-degree hypothesis on
\(S\), which is proved in the companion paper. We show that the hypothesis
can always be met by enlarging the generating set: every strongly finitely
generated \(V\), with weights of any sign, has a finite strong generating
set satisfying it, and a reduced generating set, defined for every \(V\),
is finite exactly when \(V\) is strongly finitely generated. Assuming the
finite-length conjecture, which is proved in the companion paper, the
finite-length statement holds for every finite homogeneous strong
generating set \(T\) in the form
\(O_n^\circ(V)=O_n^\circ(L(n+1),T,V)\) for some \(L\). This paper is a revised and condensed version of
arXiv:2610.19501 and arXiv:2610.35527 (Parts I and II), and supersedes them.
\end{abstract}
\maketitle

\section{Introduction}

For a vertex operator algebra (VOA) $V$, Zhu introduced the associative algebra $A_0(V)$ in his proof
of modular invariance of characters \cite{Z2}; see also Zhu's thesis \cite{Z1}.
Dong--Li--Mason generalized Zhu's construction to a family of higher-level algebras $A_n(V)=V/O_n(V)$
and established functorial links between admissible $V$--modules and $A_n(V)$--modules \cite{DLM}.
These higher-level Zhu algebras are particularly useful in settings where indecomposable representation
theory is essential; for example, modular invariance phenomena persist under $C_2$--cofiniteness without
assuming semisimplicity of $A_0(V)$ \cite{MiyC2}.

Twisted and orbifold variants are developed in
\cite{DLMtwisted,DLMmoonshine} and \cite{MiyTan,vanEkeren}. Explicit higher-level
computations appear in \cite{BVY-Heisenberg,BVY-Virasoro,AB,AB2}.
Further descriptions in \cite{DGK,BFOHY} do not give explicit presentations
by generators and relations. Such presentations can be used to construct
and analyze indecomposable modules; the passage from $A_n(V)$-modules
to admissible $V$-modules requires care even at level one \cite{BVY}.
Huang \cite{Huang} constructed an associative algebra $A^\infty(V)$ containing
Zhu's algebra and the $A_n(V)$ as subalgebras
\cite[Theorems~4.1--4.2]{Huang}; Addabbo \cite{Addabbo} showed that the
families proposed by Huang do not generate its defining ideal, already for
the rank-one Heisenberg vertex operator algebra.

The level-$n$ Zhu algebra is $A_n(V)=V/O_n(V)$, where, following \cite{AB},
\[
O_n(V)=O^L(V)+O_n^\circ(V),
\]
with $O^L(V)=\{(L(-1)+L(0))v\mid v\in V\}$ and
$O_n^\circ(V)=\Span\{u\circ_n v\mid u,v\in V\}$, the span of the circle
products \eqref{define-circ}.
For $n\ge1$ the circle relations are the main obstacle to explicit
presentations. This paper isolates them. Given a finite homogeneous
strong generating set $S$, we ask how many circle relations, attached to
how short words in $S$, generate $O_n^\circ(V)$.

\subsection*{Deep modes and the truncated field}
For homogeneous $u$, the residues $uR^n_{m,k}v$ of
Definition~\ref{def:Rmk} span a subspace $O_n^\circ(u,V)\subseteq
O_n^\circ(V)$. Modulo this subspace every deep mode is a finite
combination of retained modes (Proposition~\ref{prop:tail-AB1}):
\begin{equation}\label{eq:tail-intro}
u_{-2n-2-m}v
\;\equiv_{O_n^\circ(u,V)}\;
\sum_{j\ge -2n-1}
\!\!\left(
\sum_{i=0}^{2n+j+1}
\binom{\wt u+n}{i}
\binom{-\wt u-n}{2n+2+m+j-i}
\right)
u_j v\qquad(m\ge0).
\end{equation}
For $\wt u+n\ge0$ this is the recursion of \cite{AB}
(Remark~\ref{rem:AB-comparison}); no sign condition on the weight is
needed here. The left truncated field $Y_L(u,x)=\sum_{j\ge-2n-1}u_j\,p_{j,u}(x)$
(Definition~\ref{def:YL}) records \eqref{eq:tail-intro} at the level of
fields, $Y(u,x)\equiv_{O_n^\circ(u,V)}Y_L(u,x)$.

Such replacements are valid only for the leftmost field of a product, since
the modes acting afterwards need not preserve $O_n^\circ(V)$. Moreover,
regular iterates cannot be truncated directly: the modes of $u_{-r}v$ with
index at least $-2n-1$ expand into products with deeper modes. Section~\ref{sec:YL-calculus}
therefore proves the one-step identity (Lemma~\ref{lem:one-step-general})
\[
Y(u_{-r}v,x)
\;\equiv_{U}\;
\sum_{i\ge0} F^+_{i,r,u}(x,x)\,Y_L(u_iv,x)
\;+\;
Y_L(v,x)\,Y_L(u_{-r}\mathbf{1},x),
\]
where $U=O_n^\circ(u,V)+O_n^\circ(v,V)+\sum_{i\ge0}O_n^\circ(u_iv,V)$, with an explicit diagonal kernel $F^+_{i,r,u}(x,x)$, and iterates it along
a word (Proposition~\ref{prop:one-sided-iterate}). Each step replaces only a
leftmost field.

\subsection*{Finite length and correction residues}
For a finite homogeneous set $S$, let $O_n^\circ(N,S,V)$ be spanned by the
residues of vacuum words of length at most $N$ in letters of $S$, and let
the plus subspace $O_n^\circ(N,S,V)^+$ be spanned by shorter words and by
words of length $N$ with a nonnegative mode before the last letter
(Definition~\ref{def:OnN-SV}). Applying the residue kernel to the iterated
expansion splits the residue of a regular word $w$ into a product piece
$(wR^n_{m,k}z)_{\mathrm p}$ and one correction piece for each position.
Theorem~\ref{thm:correction-residues-plus} proves that every correction
piece lies separately in $O_n^\circ(N,S,V)^+$, so that
\[
wR^n_{m,k}z\equiv_{O_n^\circ(N,S,V)^+}(wR^n_{m,k}z)_{\mathrm p},
\]
and that the first correction is zero in $V$. The theorem holds at every
level $n\ge0$, for any finite homogeneous $S$; the errors are tracked
letter by letter. The key input is that
$(1+x)^{r+i}F^+_{i,r,u}(x,x)$ is a Laurent polynomial supported in degrees
$-r-i,\ldots,0$ (Lemma~\ref{lem:G-support}). This turns each correction into
a finite sum of product pieces of a contracted word, obtained by replacing
one negative mode by a nonnegative one, with fewer $Y_L$ factors.

The finite-length conjecture (Conjecture~\ref{conj:finite-length-zhu-relation})
asserts $O_n^\circ(V)=O_n^\circ(n+1,S,V)$ for $n\ge1$ when $S$ satisfies
the auxiliary-degree hypothesis of Definition~\ref{def:auxiliary-degree}.
It is proved in the companion paper \cite[Theorem~4.2]{Part3}, using the
correction theorem and its letter tracking.

\subsection*{Equal inputs}
For a homogeneous pair $(u,v)$ and $n\ge1$ let $\mathcal Q_n((u,v))$ be the
space of operators $z\mapsto(u_{-r}v)R^n_{m,k}z+U$
(Definition~\ref{def:Qn}). Two triangular families (A) and (B) of
$\binom{n+1}{2}$ operators each span it \cite[Proposition~4.9]{Part2}. When $u=v$, interchanging the
two modes of $u_{-1}u_{-r}\mathbf1$ reduces every even descendant order to
smaller ones (Proposition~\ref{prop:equal-input-odd-spanning}), so
\[
\dim\mathcal Q_n((u,u))\le2\left\lfloor\frac{(n+1)^2}{4}\right\rfloor.
\]
Equality holds for the Heisenberg generator $h$ and the conformal vector
$\omega$ of the universal Virasoro vertex operator algebra at $n=1,2$
\cite[\S\S5.2--5.3]{Part2}.

\subsection*{Every strongly finitely generated $V$}
Section~\ref{sec:every-V} removes the auxiliary-degree hypothesis at the
cost of enlarging the generating set. If $V$ has a finite homogeneous
strong generating set $S_0$ and $M\ge\max(1,\max\wt S_0)$, then a
homogeneous basis of a complement of $\C\mathbf1$ in
$\bigoplus_{m\le M}V_m$ satisfies Definition~\ref{def:auxiliary-degree}
with $d=\max(\wt,1)$ (Theorem~\ref{thm:always}). A reduced set $B\cup G$,
defined for every $V$, is finite exactly when $V$ is strongly finitely
generated (Theorems~\ref{thm:sharp} and~\ref{thm:every-V}). The finite-length theorem itself is not proved here. Assuming
Conjecture~\ref{conj:finite-length-zhu-relation}, which is proved in
\cite[Theorem~4.2]{Part3}, Theorem~\ref{thm:always} gives
$O_n^\circ(V)=O_n^\circ(L(n+1),T,V)$ for every finite homogeneous strong
generating set $T$ and some $L$ (Corollary~\ref{cor:finite-length-every-T}).
Theorem~\ref{thm:nodegree} gives two generating sets of the same size and
weights, one satisfying the hypothesis and one not.

This paper is a revised and condensed version of the preprints
\cite{Part1,Part2}, and supersedes them; some computations are given in
more detail there. We use the
formal calculus of \cite[Chs.~2--3]{LL} throughout.

\section{The relations in \texorpdfstring{$O^\circ_n(V)$}{On(V)} and the field \texorpdfstring{$Y_L$}{YL}}\label{zhu-algebra-definition-section}
\subsection{Conventions and residue operators}
Throughout, $V$ is a vertex operator algebra, $\N=\{0,1,2,\dots\}$, and for
$\alpha\in\C$ and $i\in\N$
\begin{equation}\label{eq:binom-coeff}
\binom{\alpha}{i}
=
\frac{\alpha(\alpha-1)\cdots(\alpha-i+1)}{i!},
\qquad \binom{\alpha}{k}=0\quad(k<0).
\end{equation}
The series $(x+y)^\alpha$ is expanded in nonnegative powers of $y$:
\begin{equation}\label{eq:binomial-expansion}
(x+y)^\alpha=\sum_{i\ge 0}\binom{\alpha}{i}x^{\alpha-i}y^i.
\end{equation}
We write $\bigl[x^M\bigr]F(x)=\Res_x\,x^{-M-1}F(x)$ for $F(x)\in\C((x))$ and
$M\in\Z$. Conformal weights $\wt u$ are integers.

For $n \in \N$, $O_n(V)$ is spanned by the vectors $(L(-1)+L(0))v$, $v\in V$,
and the circle products
\begin{equation}\label{define-circ}
u \circ_n v =
\res_x \frac{(1 + x)^{\mathrm{wt}\, u + n}Y(u, x)v}{x^{2n+2}}
\end{equation}
for homogeneous $u$ and all $v$ \cite{Z2,DLM}. In the notation of \cite{AB},
\begin{equation}\label{define-O-subsets}
O^L (V) = \{ (L(-1) + L(0))v \, | \, v \in V \} ,
\qquad O_n^\circ(V) = \mathrm{span} \{ u \circ_n v \; | \; u,v \in V\},
\end{equation}
and
\begin{equation}\label{define-O}
O_n(V) =  O^L (V) + O_n^\circ(V) .
\end{equation}
With the product
$u *_n v=\sum_{m=0}^n (-1)^m \binom{m+n}{n}\Res_x
(1+x)^{\wt u+n}x^{-n-m-1}Y(u,x)v$, $O_n(V)$ is a two-sided ideal and
$A_n(V)=V/O_n(V)$ is an associative algebra \cite{DLM}.

\begin{defn}[Congruence modulo a subspace]\label{def:W-congruence}
	Let $V$ be a vector space, and let $W\subset V$ be a subspace.  Let $V((x))$ denote the vector space of Laurent series in $x$ with coefficients in $V$.

	(1) For $a,b\in V$ we write $a\equiv_W b$ if $a-b\in W$.

	(2) For $A,B\in V((x_1))\cdots((x_r))$ we write $A\equiv_W B$ if every coefficient of
	$A-B$ lies in $W$, i.e. $A-B\in W((x_1))\cdots((x_r))$.

	(3) Let $F,G$ be linear maps from $V$ to $V((x_1))\cdots((x_r))$.
	We write $F\equiv_W G$ if
	$(F-G)v\in W((x_1))\cdots((x_r))$ for all $v\in V$; equivalently
	$F-G\in\Hom\!\bigl(V,W((x_1))\cdots((x_r))\bigr)$.
	The Laurent lower bounds may depend on the input vector.
	In particular, for ordinary operators $A,B\in\End(V)$,
	\[
	A\equiv_W B
	\quad\Longleftrightarrow\quad
	(A-B)(V)\subseteq W.
	\]
	Equivalently, $A$ and $B$ induce the same linear map from $V$ to $V/W$.
	These congruences are preserved under coefficient extraction and formal residues
	in the variables $x_1,\dots,x_r$, and under multiplication by scalars in $\C((x_1))\cdots((x_r))$.
\end{defn}

\begin{defn}[Residue operators]\label{def:Rmk}
	Let $u\in V$ be homogeneous, $n\in\N$, and define
	\begin{equation}\label{eq:Rmk-def}
	u\,R^{n}_{m,k}\,v
	\;:=\;
	\Res_x \frac{(1+x)^{\wt u+n+k}}{x^{m+2n+2}}\,Y(u,x)v.
	\end{equation}
		In particular, the case $(m,k)=(0,0)$ recovers the original circle product:
	\[
	u\,R^{n}_{0,0}\,v \;=\; u\circ_n v
	\qquad\text{by }\eqref{eq:Rmk-def}\text{ and }\eqref{define-circ}.\]
\end{defn}

\begin{lem}[Residues $uR^n_{m,k}v$ lie in $O_n^\circ(V)$]\label{Zhu-lemma}
	Let $u\in V$ be homogeneous and let $m,k\in\N$ with $m\ge k\ge 0$.
	Then for all $v\in V$, the element $u\,R^{n}_{m,k}\,v$ defined in
	\eqref{eq:Rmk-def} satisfies
	\begin{equation}\label{eq:Rmk-in-Oncirc}
	u\,R^{n}_{m,k}\,v \in O_n^\circ(V).
	\end{equation}
	Moreover, for each fixed homogeneous $u\in V$, the subspace of $O_n^\circ(V)$
	spanned by the elements $u\,R^{n}_{m,k}\,v$ (with $v\in V$ and $m\ge k\ge 0$)
	is generated by the elements with $k=0$, i.e. by
	\[
	u\,R^{n}_{m',0}\,v,
	\qquad v\in V,\; m'\in\N.
	\]
	In fact, for all $v\in V$ and $m\ge k\ge 0$ one has
	\begin{equation}\label{eq:Rmk-binomial-reduction}
	u\,R^{n}_{m,k}\,v
	=
	\sum_{t=0}^{k}\binom{k}{t}\,u\,R^{n}_{m-t,0}\,v.
	\end{equation}
\end{lem}
\begin{proof}
The inclusion \eqref{eq:Rmk-in-Oncirc} is proved in \cite{AB}. For the
identity, expand $(1+x)^{\wt u+n+k}=(1+x)^{\wt u+n}\sum_{t=0}^k\binom kt x^t$
in \eqref{eq:Rmk-def}; the summand with index $t$ is $uR^n_{m-t,0}v$, and
$m-t\ge m-k\ge0$.
\end{proof}

\begin{defn}\label{def:Onu-subspace}
	For homogeneous $u\in V$, let $O_n^\circ(u,V)\subseteq O_n^\circ(V)$ be the
	span of the residues $u\,R^{n}_{m,k}\,v$ with $v\in V$ and $m\ge k\ge0$.
\end{defn}

\begin{lem}[Circle products of vacuum descendants span $O_n^\circ(u,V)$]\label{lem:circle-from-modes}
	Fix a homogeneous element $u\in V$ and let $n\in\N$.
	Then the subspace $O_n^\circ(u,V)$ of $O_n^\circ(V)$ defined in Definition~\ref{def:Onu-subspace}
	is generated precisely by the circle products
	\[
	(u_{-r}\mathbf{1})\circ_n v,
	\qquad v\in V,\; r\ge 1.
	\]
\end{lem}

\begin{proof}
By Lemma~\ref{Zhu-lemma}, $O_n^\circ(u,V)$ is spanned by
\begin{equation}\label{eq:k0-residues-u}
	u\,R^{n}_{r,0}\,v
	\qquad (v\in V,\; r\in\N).
	\end{equation}
Fix $m\ge1$ and $v\in V$; note $\wt(u_{-m}\mathbf1)=\wt u+m-1$. The creation and derivative properties give
$Y(u_{-m}\mathbf1,x)=\frac{1}{(m-1)!}\partial_x^{m-1}Y(u,x)$.
With $F(x)=(1+x)^{\wt u+n+m-1}x^{-2n-2}$, formal integration by parts gives
\begin{equation}\label{eq:circle-Fm-1}
	(u_{-m}\mathbf{1})\circ_n v
	=
	\frac{(-1)^{m-1}}{(m-1)!}\res_x F^{(m-1)}(x)\,Y(u,x)v.
	\end{equation}
The Leibniz rule, together with
$\partial_x^k x^{-2n-2}=(-1)^k k!\binom{2n+k+1}{k}x^{-2n-2-k}$, yields
\begin{equation}\label{eq:F-derivs-closed}
	F^{(m-1)}(x)
	=
	(m-1)!\sum_{k=0}^{m-1}
	(-1)^k
	\binom{\wt u+n+m-1}{m-1-k}
	\binom{2n+k+1}{k}\,
	(1+x)^{\wt u+n+k}x^{-2n-2-k}.
	\end{equation}
Substituting into \eqref{eq:circle-Fm-1} and using \eqref{eq:Rmk-def} gives
\begin{equation}\label{eq:circle-as-residues}
	(u_{-m}\mathbf{1})\circ_n v
	=
	\sum_{k=0}^{m-1}
	(-1)^{m-1+k}
	\binom{\wt u+n+m-1}{m-1-k}
	\binom{2n+k+1}{k}\,
	\bigl(u\,R^{n}_{k,k}\,v\bigr).
	\end{equation}
Lemma~\ref{Zhu-lemma} now puts every circle product in the span of
\eqref{eq:k0-residues-u}. Conversely,
\[
uR^n_{k,k}v=uR^n_{k,0}v+\sum_{t=1}^k\binom{k}{t}uR^n_{k-t,0}v.
\]
Thus \eqref{eq:circle-as-residues} is triangular in the $k=0$ generators,
with nonzero coefficient $\binom{2n+m}{m-1}$ at $uR^n_{m-1,0}v$.
The base case is $(u_{-1}\mathbf1)\circ_n v=uR^n_{0,0}v$; induction on $m$
gives the reverse inclusion.
\end{proof}

\begin{lem}[Change of generators for $R^{n}_{m,k}$ from $(u_{-r}\mathbf1)$ to $u$]
	\label{lem:ur1-Rmk-change-of-basis}
	Let $u\in V$ be homogeneous and let $v\in V$. Fix $n\in\N$.
	Let $m,k,r\in\N$ with $r\ge 1$.
	Then
	\begin{equation}\label{eq:ur1-Rmk-in-u-Rmk}
	\begin{aligned}
	(u_{-r}\mathbf1)\,R^{n}_{m,k}v
	&=
	\sum_{m'=m}^{m+r-1}
	\Biggl(
	\sum_{a=0}^{r-1-(m'-m)}
	(-1)^a\,
	\binom{\wt u+n+k+r-1}{a}
	\\
	&\qquad\qquad\cdot
	\binom{m+2n+r-a}{r-1-a}\,
	\binom{r-1-a}{m'-m}
	\Biggr)
	\bigl(u\,R^{n}_{m',k}v\bigr).
	\end{aligned}
	\end{equation}
\end{lem}

\begin{proof}
	The creation and $L(-1)$-derivative properties give
	$Y(u_{-r}\mathbf1,x)=\frac{1}{(r-1)!}\partial_x^{r-1}Y(u,x)$, and
	$\wt(u_{-r}\mathbf1)=\wt u+r-1$. Integrating by parts $r-1$ times,
	\begin{equation}\label{eq:ur1Rmk-ibp}
	(u_{-r}\mathbf1)\,R^{n}_{m,k}v
	=
	\frac{(-1)^{r-1}}{(r-1)!}\Res_x
	\frac{d^{\,r-1}}{dx^{r-1}}
	\Bigl(\frac{(1+x)^{\wt u+n+k+r-1}}{x^{m+2n+2}}\Bigr)\,
	Y(u,x)v.
	\end{equation}
	Expand the derivative by the Leibniz rule, using
	$\frac1{a!}\partial_x^a(1+x)^\alpha=\binom{\alpha}{a}(1+x)^{\alpha-a}$ and
	$\frac1{s!}\partial_x^s x^{-(m+2n+2)}=\binom{-(m+2n+2)}{s}x^{-(m+2n+2)-s}$
	with $s=r-1-a$. Since
	$\binom{-(m+2n+2)}{r-1-a}=(-1)^{r-1-a}\binom{m+2n+r-a}{r-1-a}$, the signs
	combine to $(-1)^a$:
	\[
	\begin{aligned}
	(u_{-r}\mathbf1)\,R^{n}_{m,k}v
	={}&
	\sum_{a=0}^{r-1}
	(-1)^a
	\binom{\wt u+n+k+r-1}{a}
	\binom{m+2n+r-a}{r-1-a}\\
	&\quad\cdot\Res_x \frac{(1+x)^{\wt u+n+k}(1+x)^{r-1-a}}{x^{m+2n+r+1-a}}\,Y(u,x)v.
	\end{aligned}
	\]
	Expanding $(1+x)^{r-1-a}=\sum_{t=0}^{r-1-a}\binom{r-1-a}{t}x^t$ turns the
	residue into $\sum_t\binom{r-1-a}{t}\,uR^n_{m',k}v$ with
	$m'=m+(r-1-a)-t$. For fixed $m'$ the range $0\le t\le r-1-a$ becomes
	$0\le a\le r-1-(m'-m)$, and
	$\binom{r-1-a}{t}=\binom{r-1-a}{m'-m}$. Collecting the coefficient of
	$uR^n_{m',k}v$ gives \eqref{eq:ur1-Rmk-in-u-Rmk}.
\end{proof}

\begin{lem}[$L(-1)$--descendants and $O_n^\circ(u,V)$]\label{lem:Onu-Lminus1-inclusion}
	Fix $n\in\N$ and let $u\in V$ be homogeneous. Then
	\[
	O_n^\circ(L(-1)u,V)\subseteq O_n^\circ(u,V).
	\]
\end{lem}

\begin{proof}
By Lemma~\ref{lem:circle-from-modes} and the derivative identity
$(L(-1)u)_{-r}=r\,u_{-r-1}$, for $r\ge1$ and $v\in V$,
\[
\bigl((L(-1)u)_{-r}\mathbf1\bigr)\circ_n v
=r(u_{-r-1}\mathbf1)\circ_n v\in O_n^\circ(u,V).
\]
These circle products span $O_n^\circ(L(-1)u,V)$ by the same lemma.
The useful residue identity follows from the case $r=2$, $k=0$ of
\eqref{eq:ur1-Rmk-in-u-Rmk} and the binomial reduction in
Lemma~\ref{Zhu-lemma}, since $u_{-2}\mathbf1=L(-1)u$:
\[
(L(-1)u)R^n_{m,0}v
=-(\wt u+n+1)uR^n_{m,0}v
 +(m+2n+2)uR^n_{m+1,1}v
\qquad(m\ge0).
\]
\end{proof}

\begin{cor}\label{lem:descendant-circle-subspace-inclusion}
For homogeneous $u\in V$ and $r\ge1$,
$O_n^\circ(u_{-r}\mathbf 1,V)\subseteq O_n^\circ(u,V)$.
\end{cor}
\begin{proof}
Since $u_{-r}\mathbf1=\frac{1}{(r-1)!}L(-1)^{r-1}u$, apply
Lemma~\ref{lem:Onu-Lminus1-inclusion} $r-1$ times.
\end{proof}

\subsection{The \texorpdfstring{$p$}{p}-form of the relations in \texorpdfstring{$O_n^\circ(u,V)$}{On(u,V)}}\label{subsec:p-form}
Expanding $(1+x)^{\wt u+n}$ and $Y(u,x)v$ in \eqref{eq:Rmk-def} gives
\begin{equation}\label{eq:mode-expansion-general}
u R^n_{m,0} v
=
\sum_{i\ge 0}
\binom{\wt u+n}{i}\,
u_{\,i-(m+2n+2)}\,v\qquad(m\in\N),
\end{equation}
a finite sum on each $v$. These relations are packaged as follows.

\begin{prop}[Global generating--function form for $(1+x)^{\wt u+n}Y(u,x)$]\label{prop:Y-full-GF}
	Let $V$ be a vertex operator algebra, fix $n\in\N$, and let $u\in V$ be homogeneous.
	For each $M\in\Z$, set
	\begin{equation}\label{eq:CM-def}
	C_M(u):=\sum_{i\ge 0}\binom{\wt u+n}{i}\,u_{\,i-M-1}\in \End(V),
	\end{equation}
	where the sum is finite on each $v\in V$ by truncation.
	Then for all $v\in V$,
\begin{equation}\label{eq:Y-full-GF-exact}
(1+x)^{\wt u+n}Y(u,x)v=\sum_{M\in\Z} C_M(u)v\,x^M.
\end{equation}
	Moreover, in the sense of Definition~\ref{def:W-congruence},
	\begin{equation}\label{eq:Y-full-GF-cutoff}
	Y(u,x)v \equiv_{O_n^\circ(u,V)} \frac{1}{(1+x)^{\wt u+n}}\sum_{M\le 2n} C_M(u)v\,x^M.
	\end{equation}
	Equivalently, $C_M(u)v=u R^n_{m,0} v\in O_n^\circ(u,V)$ for all $v\in V$ and all $M\ge 2n+1$, where $M=m+2n+1$.
\end{prop}
\begin{proof}
The coefficient of $x^M$ in $(1+x)^{\wt u+n}Y(u,x)v$ is
$\sum_{i\ge0}\binom{\wt u+n}{i}u_{i-M-1}v=C_M(u)v$, which proves
\eqref{eq:Y-full-GF-exact}. For $M=m+2n+1$ with $m\ge0$ this coefficient is
$uR^n_{m,0}v$ by \eqref{eq:Rmk-def}. Removing these coefficients and
multiplying by $(1+x)^{-\wt u-n}$ (Definition~\ref{def:W-congruence}) gives
\eqref{eq:Y-full-GF-cutoff}.
\end{proof}

\begin{prop}[Mode--grouped $p$--form for $Y(u,x)$]\label{prop:Y-full-p-form}
	Let $V$ be a vertex operator algebra, fix $n\in\N$, and let $u\in V$ be homogeneous.
	Let $C_M(u)$ be as in \eqref{eq:CM-def}.
	Then for every $v\in V$ we have the identity
	\begin{equation}\label{eq:CM-to-pform}
	\frac{1}{(1+x)^{\wt u + n}}\sum_{M\le 2n} C_M(u)v\,x^M
	=
	\sum_{j\ge -2n-1} u_j v\,p_{j,u}(x)
	\qquad\text{in }V((x)),
	\end{equation}
	where for each $j\ge -2n-1$ the scalar series $p_{j,u}(x)\in\C((x))$ is given by
	\begin{equation}\label{eq:pj-def}
	p_{j,u}(x)=\frac{1}{(1+x)^{\wt u + n}}\sum_{i=0}^{2n+j+1}\binom{\wt u + n}{i}\,x^{\,i-j-1}.
	\end{equation}
	Hence, in the sense of Definition~\ref{def:W-congruence},
	\begin{equation}\label{eq:Y-pform-main}
	Y(u,x)v \equiv_{O_n^\circ(u,V)} \sum_{j\ge -2n-1} u_j v\,p_{j,u}(x).
	\end{equation}
\end{prop}
\begin{proof}
Substitute \eqref{eq:CM-def} in the left side of \eqref{eq:CM-to-pform} and
reindex by $j=i-M-1$; the condition $M\le2n$ becomes $i\le 2n+j+1$. This gives
\eqref{eq:CM-to-pform}, and \eqref{eq:Y-full-GF-cutoff} gives
\eqref{eq:Y-pform-main}.
\end{proof}

\begin{lem}[$p$--form decomposition: principal part vs.\ tail]\label{lem:p-decomposition}
	Fix $n\in\N$ and homogeneous $u\in V$. For each $j\ge -2n-1$, there is a unique series
	$P_{j,u}(x)\in\C[[x]]$ such that for $p_{j,u}(x)$ from \eqref{eq:pj-def}, we have
\begin{equation}\label{eq:p-P-decomp}
p_{j,u}(x)=x^{-j-1}+x^{2n+1}P_{j,u}(x),
\end{equation}
	and its coefficients are
	\begin{equation}\label{eq:P-coeff}
	P_{j,u}(x)
	=
	\sum_{m\ge0}
	\left(
	\sum_{i=0}^{2n+j+1}
	\binom{\wt u+n}{i}
	\binom{-\wt u-n}{2n+2+m+j-i}
	\right)x^m.
	\end{equation}
	Suppose $\wt u+n\in\Z_{\ge 0}$.
	If $\wt u+n\le 2n+j+1$, then $P_{j,u}(x)=0$, that is, $p_{j,u}(x)=x^{-j-1}$.
	If $\wt u+n\ge 2n+j+2$, then $P_{j,u}(0)=-\binom{\wt u+n}{2n+j+2}\ne0$.
\end{lem}
\begin{proof}
Expanding $(1+x)^{-\wt u-n}=\sum_{k\ge0}\binom{-\wt u-n}{k}x^k$ in
\eqref{eq:pj-def} gives
\[
p_{j,u}(x)=\sum_{i=0}^{2n+j+1}\sum_{k\ge0}\binom{\wt u+n}{i}\binom{-\wt u-n}{k}\,x^{\,i+k-j-1}.
\]
The coefficient of $x^{e}$ with $e\le 2n$ is
$\sum_{i}\binom{\wt u+n}{i}\binom{-\wt u-n}{e+j+1-i}$, where $0\le e+j+1\le 2n+j+1$, so
$i$ runs over all of $0,\dots,e+j+1$; by Vandermonde's identity this is
$[x^{e+j+1}](1+x)^{\wt u+n}(1+x)^{-\wt u-n}=\delta_{e,-j-1}$. Hence
$p_{j,u}(x)-x^{-j-1}\in x^{2n+1}\C[[x]]$, and reading off the coefficient of
$x^{2n+1+m}$, $m\ge0$, gives \eqref{eq:P-coeff}.

Let $\wt u+n\in\Z_{\ge0}$ and $K=2n+2+m+j\ge1$. If $\wt u+n\le2n+j+1$, the
inner sum in \eqref{eq:P-coeff} contains every $i$ with
$\binom{\wt u+n}{i}\ne0$, so it equals
$[x^{K}](1+x)^{\wt u+n}(1+x)^{-\wt u-n}=0$. If $\wt u+n\ge2n+j+2$, then at
$m=0$ the same full convolution vanishes and the only omitted term is
$i=2n+j+2$, with $\binom{-\wt u-n}{0}=1$; hence
$P_{j,u}(0)=-\binom{\wt u+n}{2n+j+2}$, which is nonzero because
$0\le 2n+j+2\le\wt u+n$.
\end{proof}
\begin{lem}[Higher derivative structure of the $p$--series]\label{lem:p-higher-derivatives}
	Fix $n\in\N$ and homogeneous $u\in V$. Let $j\ge -2n-1$ and $r\in\N$ with $r\ge 1$.
	Let $p_{j,u}(x)$ be the series from \eqref{eq:pj-def}. Define
	\begin{equation}\label{eq:pjmu-def}
	p_{j,r,u}(x):=\frac{1}{(r-1)!}\frac{d^{r-1}}{dx^{r-1}}\,p_{j,u}(x)\in\C((x)).
	\end{equation}
	\begin{enumerate}
		\item[(i)] More explicitly, using \eqref{eq:pjmu-def} and \eqref{eq:pj-def}, we have the ``pulled-out factor'' form
	\begin{equation}\label{eq:pm-factor-form}
	\begin{aligned}
	p_{j,r,u}(x)
	&=
	\frac{1}{(1+x)^{\wt u+n+r-1}}
	\sum_{s=0}^{r-1}
	\binom{-\wt u-n}{r-1-s}(1+x)^s\\
	&\qquad\cdot
	\sum_{i=0}^{2n+j+1}
	\binom{\wt u+n}{i}\binom{i-j-1}{s}\,x^{\,i-j-1-s}.
	\end{aligned}
	\end{equation}

				\item[(ii)] There is a unique series $P_{j,r,u}(x)\in\C[[x]]$ such that
		\begin{equation}\label{eq:pm-Pm-decomp}
		p_{j,r,u}(x)=\binom{-j-1}{r-1}x^{-j-r}+x^{2n+2-r}P_{j,r,u}(x).
		\end{equation}

		Moreover,
		\begin{equation}\label{eq:Pm-coeff-scaling}
		P_{j,r,u}(x)
		=
		\sum_{t\ge0}\binom{2n+1+t}{r-1}
		\left(
		\sum_{i=0}^{2n+j+1}
		\binom{\wt u+n}{i}\binom{-\wt u-n}{2n+2+t+j-i}
		\right)x^t.
		\end{equation}
		In particular, if $0\le\wt u+n\le 2n+j+1$, then $P_{j,r,u}(x)=0$.
	\end{enumerate}
\end{lem}
\begin{proof}
(i) Apply the Leibniz rule to \eqref{eq:pj-def}, with
$\frac{1}{q!}\partial_x^q(1+x)^{-(\wt u+n)}=\binom{-\wt u-n}{q}(1+x)^{-(\wt u+n)-q}$
and
$\frac{1}{s!}\partial_x^sx^{\,i-j-1}=\binom{i-j-1}{s}x^{\,i-j-1-s}$.

(ii) Apply $\frac{1}{(r-1)!}\partial_x^{r-1}$ to \eqref{eq:p-P-decomp}. The
term $x^{-j-1}$ gives $\binom{-j-1}{r-1}x^{-j-r}$, and the derivative of
$x^{2n+1}P_{j,u}(x)$ is divisible by $x^{2n+2-r}$; this defines
$P_{j,r,u}(x)$. Differentiating \eqref{eq:P-coeff}
termwise gives \eqref{eq:Pm-coeff-scaling}. If $0\le\wt u+n\le2n+j+1$ then
$P_{j,u}=0$ by Lemma~\ref{lem:p-decomposition}, so $P_{j,r,u}=0$.
\end{proof}

\subsection{Left truncated fields and the tail recursion}

\begin{defn}[Left truncated field]\label{def:YL}
	Fix $n\in\N$ and let $u\in V$ be homogeneous. Define the \emph{left truncated field}
	\begin{equation}\label{eq:YL-pform-def}
	Y_L(u,x):=\sum_{j\ge -2n-1} u_j\,p_{j,u}(x)\ \in\ \Hom\!\bigl(V,V((x))\bigr),
	\end{equation}
	where $p_{j,u}(x)\in\C((x))$ is given by \eqref{eq:pj-def} (and $p_{j,u}(x)=0$ for $j<-2n-1$).
	For an arbitrary $u\in V$, $Y_L(u,x)$ is defined by linearity from the homogeneous
	components of $u$; this is well defined because $p_{j,u}(x)$ depends on $u$ only through $\wt u$.
\end{defn}

\begin{lem}[Comparing $Y$ and $Y_L$ modulo $O_n^\circ(V)$]\label{lem:Y-tilde-YL}
	Let $n\in\N$ and let $u\in V$ be homogeneous. Then, in the sense of Definition~\ref{def:W-congruence},
	\[
	Y(u,x)\equiv_{O_n^\circ(u,V)} Y_L(u,x).
	\]
	In particular, since $O_n^\circ(u,V)\subseteq O_n^\circ(V)$, we have $Y(u,x)\equiv_{O_n^\circ(V)} Y_L(u,x)$.
\end{lem}
\begin{proof}
This is \eqref{eq:Y-pform-main} with Definition~\ref{def:YL}.
\end{proof}

\begin{defn}\label{plus-minus-split}
	Let $F(x)=\sum_{t\in\Z}F_t x^t\in \End(V)[[x,x^{-1}]]$. Define
	\[
	F^+(x):=\sum_{t\ge0}F_t x^t,\qquad F^-(x):=\sum_{t<0}F_t x^t.
	\]
	In particular, for $Y(u,x)=\sum_{k\in\Z}u_k x^{-k-1}$ we set
	\[
	Y^+(u,x):=\sum_{k\le -1}u_k x^{-k-1},\qquad
	Y^-(u,x):=\sum_{k\ge 0}u_k x^{-k-1}.
	\]
\end{defn}

\begin{prop}[Tail recursion for $Y(u,x)$]\label{prop:tail-AB1}
	Let $u\in V$ be homogeneous. For every $v\in V$ and $m\in\N$,
	\begin{equation}\label{eq:tail-general}
	u_{-2n-2-m}v
	\;\equiv_{O_n^\circ(u,V)}\;
	\sum_{j\ge -2n-1}
	\left(
	\sum_{i=0}^{\,2n+j+1}
	\binom{\wt u+n}{i}\,
	\binom{-\wt u-n}{\,2n+2+m+j-i\,}
	\right)
	u_j v,
	\end{equation}
	where for each fixed $v\in V$ the sum over $j$ is finite. No condition on
	the sign of $\wt u+n$ is needed.
\end{prop}
\begin{proof}
Fix $v\in V$. By Definition~\ref{def:YL} and \eqref{eq:p-P-decomp},
\begin{equation}\label{eq:YL-band-tail-split}
Y_L(u,x)v
=
\sum_{j\ge -2n-1} u_j v\,x^{-j-1}
\;+\;
x^{2n+1}\sum_{j\ge -2n-1} u_j v\,P_{j,u}(x).
\end{equation}
The first sum has degree at most $2n$ in $x$. For $m\ge0$, by Lemma~\ref{lem:Y-tilde-YL},
\[
u_{-2n-2-m}v
=[x^{2n+1+m}]Y(u,x)v
\equiv_{O_n^\circ(u,V)}[x^{2n+1+m}]Y_L(u,x)v
=\sum_{j\ge-2n-1}\bigl([x^m]P_{j,u}(x)\bigr)u_jv,
\]
and \eqref{eq:P-coeff} gives
\eqref{eq:tail-general}.
\end{proof}

\begin{rem}[Weight regimes and the recursion of \cite{AB}]\label{rem:AB-comparison}\label{rem:YL-cases}\label{prop:AB-specialization}
By Lemma~\ref{lem:p-decomposition}, if $\wt u<-n$ every retained mode may
contribute to the tail in \eqref{eq:YL-band-tail-split}; if $\wt u=-n$, then
$p_{j,u}(x)=x^{-j-1}$ for all $j$, so $Y_L(u,x)$ deletes the modes below
$-2n-1$; and if $\wt u>-n$, then $p_{j,u}(x)=x^{-j-1}$ exactly for
$j\ge\wt u-n-1$. In the last case the coefficients in
\eqref{eq:tail-general} collapse to the closed form of \cite{AB}:
\begin{equation}\label{recursion-n-equation-2}
u_{-2n-k-2 }v \ \equiv_{O_n^\circ(V)}\
(-1)^{k+1}
\sum_{\ell = 1}^{n+ \wt u }
\binom{\wt u + n + k}{\ell-1}
\binom{\wt u + n + k-\ell}{n+\wt u -\ell }
u_{\wt u - n - \ell - 1} v
\qquad(k\ge0).
\end{equation}
Indeed, for $j\ge\wt u-n-1$ the coefficient in \eqref{eq:tail-general}
with $m=k$ is, by Vandermonde's identity,
\[
\sum_{i=0}^{\wt u+n}\binom{\wt u+n}{i}\binom{-\wt u-n}{2n+2+k+j-i}=\binom{0}{2n+2+k+j}=0.
\] For $j=\wt u-n-\ell-1$, $1\le\ell\le\wt u+n$, it is
$\sum_{i=0}^{p}\binom ai\binom{-a}{T-i}$ with $a=\wt u+n$, $p=a-\ell$ and
$T=a+k+1-\ell$. For integers $a\ge1$ and $T>p\ge0$, $p<a$,
\[
\sum_{i=0}^{p}\binom ai\binom{-a}{T-i}
=\frac{(a-p)(T-p)}{aT}\binom ap\binom{-a}{T-p},
\]
since the right side minus its value at $p-1$ is
$\binom ap\binom{-a}{T-p}$ and its value at $p=0$ is $\binom{-a}{T}$.
With $\binom{-a}{k+1}=(-1)^{k+1}\binom{a+k}{k+1}$ this equals
$(-1)^{k+1}\binom{a+k}{\ell-1}\binom{a+k-\ell}{a-\ell}$, which is
\eqref{recursion-n-equation-2}.
\end{rem}

\begin{rem}[Polynomiality of $Y_L$]
	\label{rem:YL-residue-tautology}\label{rem:YL-tautology}
	By Definition~\ref{def:YL},
	\((1+x)^{\wt u+n}Y_L(u,x)v\) is a Laurent polynomial with no powers above
	\(x^{2n}\) for every \(v\in V\). Hence, for all \(m\ge k\ge0\),
	\[
	\Res_x\frac{(1+x)^{\wt u+n+k}}{x^{m+2n+2}}Y_L(u,x)v=0.
	\]
\end{rem}

\subsection{Numerators of the \texorpdfstring{$p$}{p}-series}\label{subsec:Phi-basic}
\begin{defn}[Numerator for $p_{j,r,u}(x)$]\label{def:Phi-jru}
	Fix $n\in\N$ and let $u\in V$ be homogeneous. For integers $r\ge 1$ and
	$j\ge -2n-1$, define
	\begin{equation}\label{eq:Phi-jru}
	\Phi_{j,r,u}(x)
	:=
	\sum_{s=0}^{r-1}
	\binom{-\wt u-n}{\,r-1-s\,}(1+x)^s
	\sum_{i=0}^{2n+j+1}
	\binom{\wt u+n}{\,i\,}\binom{i-j-1}{\,s\,}\,x^{\,i-j-1-s},
	\end{equation}
	so that the Leibniz rule applied to \eqref{eq:pjmu-def} gives
	\begin{equation}\label{eq:p-from-Phi-r}
	p_{j,r,u}(x)
	=
	\frac{1}{(1+x)^{\wt u+n+r-1}}\;\Phi_{j,r,u}(x).
	\end{equation}
\end{defn}
\begin{lem}[Generating-function packaging for $\Phi_{b,r,u}(x)$]
	\label{lem:Phi-y-packaging}
	Fix $n\in\N$ and let $u\in V$ be homogeneous.  Let $r\ge 1$ and $b\ge -2n-1$.
	Then $\Phi_{b,r,u}(x)$ from Definition~\ref{def:Phi-jru} admits the coefficient-extraction form
	\begin{equation}\label{eq:Phi-y-packaging}
	\Phi_{b,r,u}(x)
	=
	\bigl[y^{r-1}\bigr]\,
	(1+y)^{-\wt u-n}\;
	\sum_{p=0}^{2n+b+1}
	\binom{\wt u+n}{p}\,
	\Bigl(x+y(1+x)\Bigr)^{\,p-b-1}.
	\end{equation}
\end{lem}

\begin{proof}
Expand in nonnegative powers of $y$ by \eqref{eq:binomial-expansion}:
\[
\begin{aligned}
&[y^{r-1}](1+y)^{-\wt u-n}\sum_{p=0}^{2n+b+1}
\binom{\wt u+n}p\bigl(x+y(1+x)\bigr)^{p-b-1}\\
&\quad=\sum_{s=0}^{r-1}\binom{-\wt u-n}{r-1-s}(1+x)^s
\sum_{p=0}^{2n+b+1}\binom{\wt u+n}p\binom{p-b-1}s x^{p-b-1-s}\\
&\quad=\Phi_{b,r,u}(x)
\end{aligned}
\]
by Definition~\ref{def:Phi-jru}. Both coefficient convolutions are finite.
\end{proof}

\begin{lem}[Coefficient formula for $\Phi_{j,r,u}(x)$ and the cutoff $2n-d$]
	\label{lem:Phi-coeff-cutoff}
	Fix $n\in\N$ and let $u\in V$ be homogeneous.  Fix $r\ge 1$ and $j\ge -2n-1$.
	Then for every $d\in\Z$ we have
	\begin{equation}\label{eq:Phi-coeff-formula-cutoff}
	[x^d]\Phi_{j,r,u}(x)
	=
	\sum_{t=0}^{\min(r-1,\,2n-d)}
	\binom{\wt u+n}{\,d+j+1+t\,}\,
	\binom{d+t}{t}\,
	\binom{d-(\wt u+n)}{\,r-1-t\,},
	\end{equation}
	the sum being empty when $2n-d<0$.
\end{lem}

\begin{proof}
	In Lemma~\ref{lem:Phi-y-packaging} the variable $y$ only records the
	derivative order, so $[x^d]$ may be taken first. Write
	$x+y(1+x)=x(1+y)+y$ and expand in powers of $y$ by
	\eqref{eq:binomial-expansion}. Only the term $y^t$ with $t=p-j-1-d$
	contributes to $[x^d]$:
	\[
	[x^d]\bigl(x(1+y)+y\bigr)^{p-j-1}=\binom{d+t}{t}(1+y)^d\,y^t,
	\qquad t=p-j-1-d,
	\]
	and this is zero if $t<0$. The range $0\le p\le2n+j+1$ becomes
	$0\le t\le2n-d$, so \eqref{eq:Phi-y-packaging} with $b=j$ gives
	\[
	[x^d]\Phi_{j,r,u}(x)
	=\sum_{t=0}^{2n-d}
	\binom{\wt u+n}{d+j+1+t}\binom{d+t}{t}\,
	[y^{r-1-t}](1+y)^{d-(\wt u+n)}.
	\]
	The last factor is $\binom{d-(\wt u+n)}{r-1-t}$, which vanishes for
	$t>r-1$.
\end{proof}

\begin{cor}[Laurent support and shifted polynomial of $\Phi_{j,r,u}(x)$]
	\label{cor:Phi-Laurent-and-shifted-poly}
	Fix $n\in\N$, let $u\in V$ be homogeneous, and let $r\ge 1$ and $j\ge -2n-1$.
	Then $\Phi_{j,r,u}(x)\in\C[x,x^{-1}]$ is a finite Laurent polynomial supported in degrees
	$-j-r\le d\le 2n$, i.e.
	\begin{equation}\label{eq:Phi-Laurent-expansion}
	\Phi_{j,r,u}(x)=\sum_{d=-j-r}^{2n}	\sum_{t=0}^{\,2n-d\,}
	\binom{\wt u+n}{\,d+j+1+t\,}\,
	\binom{d+t}{\,t\,}\,
	\binom{d-(\wt u+n)}{\,r-1-t\,}x^d.
	\end{equation}
	In particular,
	$x^{j+r}\Phi_{j,r,u}(x)\in\C[x]$ and $\deg\!\bigl(x^{j+r}\Phi_{j,r,u}\bigr)\le 2n+j+r$.
	Moreover, if $j\le -1$ then $\Phi_{j,r,u}(x)\in\C[x]$ and $\deg \Phi_{j,r,u}\le 2n$.
\end{cor}

\begin{proof}
	The bound $d\le2n$ is the emptiness of the sum in
	\eqref{eq:Phi-coeff-formula-cutoff} for $d>2n$. For the lower bound,
	every monomial in \eqref{eq:Phi-jru} has exponent
	$i-j-1-s\ge-j-1-(r-1)=-j-r$. If $j\le-1$, then $i-j-1\ge0$, so
	$\binom{i-j-1}{s}=0$ unless $s\le i-j-1$; every surviving exponent
	therefore lies in $[0,2n]$.
\end{proof}

\section{Calculus for the left truncated field \texorpdfstring{$Y_L$}{YL}}\label{sec:YL-calculus}

Fix $n\in\N$. Deep-mode replacements modulo $O_n^\circ(V)$ are valid only for
the leftmost factor of a product (the operator acting last). This section
proves the replacement, derivative, commutator and one-step identities for
$Y_L$ that respect this restriction.

\subsection{The truncation difference}

For $u\in V$ define the \emph{truncation difference}
\begin{equation}\label{eq:Delta-def}
\Delta(u,x):=Y_L(u,x)-Y(u,x).
\end{equation}

\begin{prop}[Basic properties of $Y_L$]\label{prop:YL-On-truncation}
	Let $u\in V$ be homogeneous.
	\begin{enumerate}[label=\textup{(\arabic*)}]
		\item \textup{(Band and tail)} With $P_{j,u}(x)\in\C[[x]]$ as in \eqref{eq:p-P-decomp},
		\begin{equation}\label{eq:left-level-YL}
		Y_L(u,x)
		=
		\sum_{j=-2n-1}^{-1}u_j\,p_{j,u}(x)
		+\sum_{j\ge0}u_j\bigl(x^{-j-1}+x^{2n+1}P_{j,u}(x)\bigr),
		\end{equation}
		and $p_{j,u}(x)\in\C[[x]]$ for $-2n-1\le j\le-1$.
		\item \textup{(Singular part)} $Y_L^-(u,x)=Y^-(u,x)$, and
		\begin{equation}\label{eq:YL-plus-band-tail}
		Y_L^+(u,x)
		=
		\sum_{j=-2n-1}^{-1}u_j\,p_{j,u}(x)
		+x^{2n+1}\sum_{j\ge0}u_j\,P_{j,u}(x).
		\end{equation}
		\item \textup{(Truncation difference)}
		\[
		\Delta(u,x)\in\Hom\!\bigl(V,O_n^\circ(u,V)\bigr)[[x]].
		\]
		In particular $Y(u,x)\equiv_{O_n^\circ(u,V)}Y_L(u,x)$.
	\end{enumerate}
\end{prop}

\begin{proof}
	\textup{(1)} By Definition~\ref{def:YL}, $Y_L(u,x)=\sum_{j\ge-2n-1}u_j\,p_{j,u}(x)$.  For
	$-2n-1\le j\le-1$, every exponent $i-j-1$ in \eqref{eq:pj-def} is nonnegative and
	$(1+x)^{-\wt u-n}\in\C[[x]]$, so $p_{j,u}(x)\in\C[[x]]$.  For $j\ge0$, \eqref{eq:p-P-decomp}
	gives $p_{j,u}(x)=x^{-j-1}+x^{2n+1}P_{j,u}(x)$.

	\textup{(2)} Apply Definition~\ref{plus-minus-split} to \eqref{eq:left-level-YL}.  For each
	$w\in V$ the sum $Y_L(u,x)w$ is finite, since $u_jw=0$ for $j\gg0$.  The only negative powers
	of $x$ in \eqref{eq:left-level-YL} are the terms $u_jx^{-j-1}$ with $j\ge0$, so
	$Y_L^-(u,x)=\sum_{j\ge0}u_jx^{-j-1}=Y^-(u,x)$, and the remaining terms give
	\eqref{eq:YL-plus-band-tail}.

	\textup{(3)} By \textup{(2)}, $\Delta(u,x)=Y_L^+(u,x)-Y^+(u,x)=\sum_{t\ge0}D_tx^t$ with
	$D_t\in\End(V)$.  Lemma~\ref{lem:Y-tilde-YL} gives $\Delta(u,x)v\in O_n^\circ(u,V)((x))$ for
	every $v\in V$, that is, $D_tv\in O_n^\circ(u,V)$ for all $t\ge0$ and $v\in V$.  The last
	statement uses $O_n^\circ(u,V)\subseteq O_n^\circ(V)$.
\end{proof}

\begin{lem}[Leftmost replacement]\label{cor:left-replacement-YL}
	Let $u_1\in V$ be homogeneous and let $u_2,\dots,u_r,v\in V$.  Then
	\begin{equation}\label{eq:leftmost-YL}
	Y(u_1,x_1)\,Y(u_2,x_2)\cdots Y(u_r,x_r)v
	\;\equiv_{\,O_n^\circ(u_1,V)\,}\;
	Y_L(u_1,x_1)\,Y(u_2,x_2)\cdots Y(u_r,x_r)v
	\end{equation}
	in $V((x_1))\cdots((x_r))$.  In particular, the two sides are congruent modulo
	$O_n^\circ(V)$.
\end{lem}

\begin{proof}
	Set $w:=Y(u_2,x_2)\cdots Y(u_r,x_r)v\in V((x_2))\cdots((x_r))$.  By \eqref{eq:Delta-def}, the
	difference of the two sides of \eqref{eq:leftmost-YL} is $\Delta(u_1,x_1)w$.  Each coefficient
	$c\in V$ of $w$ contributes $\Delta(u_1,x_1)c$, whose coefficients lie in $O_n^\circ(u_1,V)$
	by Proposition~\ref{prop:YL-On-truncation}\textup{(3)}.
\end{proof}
Replacing an inner factor $Y(u_k,x_k)$, $k\ge2$, by $Y_L(u_k,x_k)$ would
instead produce the error term with $\Delta(u_k,x_k)$ in position $k$, and
the modes of $u_1,\dots,u_{k-1}$ need not preserve $O_n^\circ(V)$; we never
replace a non-leftmost factor.

\begin{lem}[$L(-1)$--descendants]\label{lem:YL-descendants}
	Let $u\in V$ be homogeneous and let $m\ge1$.
	\begin{enumerate}[label=\textup{(\alph*)}]
		\item For the untruncated field of the descendant,
		\begin{equation}\label{eq:Y-descendants-via-YL-derivative}
		Y(u_{-m}\mathbf{1},x)
		\;\equiv_{\,O_n^\circ(u,V)\,}\;
		\frac{1}{(m-1)!}\,\frac{d^{\,m-1}}{dx^{\,m-1}}Y_L(u,x).
		\end{equation}
		\item Let $Y_L(u_{-m}\mathbf1,x)$ denote the left truncated field
		(Definition~\ref{def:YL}) of the homogeneous vector $u_{-m}\mathbf1$, not the derivative
		field of Convention~\ref{conv:descendant-derivative}.  Then
		\begin{equation}\label{eq:YL-descendants-derivative}
		Y_L(u_{-m}\mathbf{1},x)
		\;\equiv_{\,O_n^\circ(u,V)\,}\;
		\frac{1}{(m-1)!}\,\frac{d^{\,m-1}}{dx^{\,m-1}}Y_L(u,x).
		\end{equation}
		\item With $p_{j,m,u}(x)$ as in \eqref{eq:pjmu-def},
		\begin{equation}\label{eq:YL-descendants-p}
		\frac{1}{(m-1)!}\,\frac{d^{\,m-1}}{dx^{\,m-1}}Y_L(u,x)
		=
		\sum_{j\ge -2n-1} u_j\,p_{j,m,u}(x).
		\end{equation}
	\end{enumerate}
\end{lem}

\begin{proof}
	\textup{(a)} By the creation and translation properties,
	$u_{-m}\mathbf1=\frac{1}{(m-1)!}L(-1)^{m-1}u$, and the $L(-1)$--derivative property gives
	$Y(u_{-m}\mathbf1,x)=\frac{1}{(m-1)!}\frac{d^{m-1}}{dx^{m-1}}Y(u,x)$.  Hence
	\[
	Y(u_{-m}\mathbf1,x)-\frac{1}{(m-1)!}\frac{d^{\,m-1}}{dx^{\,m-1}}Y_L(u,x)
	=
	-\frac{1}{(m-1)!}\frac{d^{\,m-1}}{dx^{\,m-1}}\Delta(u,x).
	\]
	Applied to $v\in V$, each coefficient of the right side is a scalar multiple of a coefficient of
	$\Delta(u,x)v$, which lies in $O_n^\circ(u,V)$ by
	Proposition~\ref{prop:YL-On-truncation}\textup{(3)}.

	\textup{(b)} By Proposition~\ref{prop:YL-On-truncation}\textup{(3)} applied to the homogeneous
	vector $u_{-m}\mathbf1$,
	\[
	Y_L(u_{-m}\mathbf1,x)\equiv_{O_n^\circ(u_{-m}\mathbf1,V)}Y(u_{-m}\mathbf1,x).
	\]
	Since $u_{-m}\mathbf1=\frac{1}{(m-1)!}L(-1)^{m-1}u$ and
	$O_n^\circ(\cdot,V)$ is unchanged when its first argument is multiplied by a nonzero scalar,
	$m-1$ applications of Lemma~\ref{lem:Onu-Lminus1-inclusion} give
	$O_n^\circ(u_{-m}\mathbf1,V)\subseteq O_n^\circ(u,V)$.  Combine with \textup{(a)}.

	\textup{(c)} For each $v\in V$ the sum $Y_L(u,x)v=\sum_{j\ge-2n-1}u_jv\,p_{j,u}(x)$ is finite,
	so it may be differentiated termwise, and \eqref{eq:pjmu-def} gives \eqref{eq:YL-descendants-p}.
\end{proof}

The congruence \eqref{eq:YL-descendants-derivative} compares the two possible meanings of
$Y_L(u_{-r}\mathbf1,x)$ only when this field acts last.  In iterated products we fix one of them.

\begin{conv}[Vacuum descendants in products]\label{conv:descendant-derivative}
	Let $u\in V$ be homogeneous and let $r\ge1$.  From now on, in every product of fields (in
	particular in Lemma~\ref{lem:one-step-general}, Proposition~\ref{prop:one-sided-iterate},
	and Section~\ref{sec:finite-length}), the symbol $Y_L(u_{-r}\mathbf1,x)$ denotes the
	derivative field
	\begin{equation}\label{eq:descendant-derivative-convention}
	Y_L(u_{-r}\mathbf1,x):=\frac{1}{(r-1)!}\,\partial_x^{\,r-1}Y_L(u,x),
	\end{equation}
	and $Y_L^{\pm}(u_{-r}\mathbf1,x)$ denote its regular and singular parts.  For $r=1$ this is
	$Y_L(u,x)$.  This is a choice of notation, not a congruence.  When $Y_L(u_{-r}\mathbf1,x)$ is
	the leftmost factor, the derivative field and the truncated field of the vector
	$u_{-r}\mathbf1$ are congruent modulo $O_n^\circ(u,V)$ by
	\eqref{eq:YL-descendants-derivative}; when it is not the leftmost factor, the two products need
	not be congruent, and only the derivative field is meant.
\end{conv}

Since $\partial_x$ maps $\C[[x]]$ to itself and maps $x^{-j-1}$ ($j\ge0$) to a multiple of
$x^{-j-2}$, it commutes with taking regular and singular parts:
$\bigl(\partial_x^{r-1}F(x)\bigr)^\pm=\partial_x^{r-1}F^\pm(x)$.  In particular, for the
derivative field of Convention~\ref{conv:descendant-derivative},
$Y_L^\pm(u_{-r}\mathbf1,x)=\frac{1}{(r-1)!}\partial_x^{r-1}Y_L^\pm(u,x)$ and
$Y_L^-(u_{-r}\mathbf1,x)=Y^-(u_{-r}\mathbf1,x)$.

\subsection{Products and commutators with the regular part of \texorpdfstring{$Y_L$}{YL}}

\begin{lem}[Products with $Y_L$]\label{lem:Yprime-plus-product}
	\begin{enumerate}[label=\textup{(\alph*)}]
		\item Let $b_1,\dots,b_k\in V$ be homogeneous, and let each $G_\ell(x)$ be one of
		$Y_L(b_\ell,x)$, $Y_L^{+}(b_\ell,x)$, $Y_L^{-}(b_\ell,x)$, or $\frac{1}{(r-1)!}\partial_x^{r-1}$
		applied to one of these, for some $r\ge1$.  Then for every $z\in V$, the vector
		$G_1(x)\cdots G_k(x)z$ is a finite sum of terms $f(x)y$ with $f(x)\in\C((x))$ and $y\in V$.
		Consequently $Y(a,x)G_1(x)\cdots G_k(x)z\in V((x))$ for every $a\in V$.
		\item Let $u\in V$ be homogeneous, $r\ge1$, and
		$G(x):=\frac{1}{(r-1)!}\partial_x^{r-1}Y_L^+(u,x)$.  For all $v,w\in V$,
		\[
		Y(v,x)\,G(x)\,w\in V((x)),
		\qquad
		G(x)\,Y(v,x)\,w\in V((x)).
		\]
		\item With $u,r,G$ as in \textup{(b)}, the products $G(x_1)Y(v,x_2)w$ and $Y(v,x_2)G(x_1)w$
		lie in $V[[x_1]]((x_2))$.  Setting $x_1=x_2=x$ is a well-defined linear map
		$V[[x_1]]((x_2))\to V((x))$; it sends these two products to $G(x)Y(v,x)w$ and $Y(v,x)G(x)w$,
		and it is compatible with multiplication by elements of $\C[[x_1]]((x_2))$.
	\end{enumerate}
\end{lem}

\begin{proof}
	\textup{(a)} By Definition~\ref{def:YL} and Proposition~\ref{prop:YL-On-truncation}, each $G(x)$
	of the listed types has the form $\sum_{j\ge-2n-1}b_j\,g_j(x)$, where $g_j(x)\in\C((x))$ is
	$p_{j,b}(x)$, its regular or singular part, or a derivative of one of these.  For $y\in V$
	only the finitely many $j\ge-2n-1$ with $b_jy\ne0$ contribute, so
	$G(x)\bigl(f(x)y\bigr)=\sum_jf(x)g_j(x)\,b_jy$ is a finite sum of the required form.  Induction
	on $k$, starting from $G_k(x)z$, proves the first claim, and then
	$Y(a,x)\sum_if_i(x)y_i=\sum_if_i(x)Y(a,x)y_i\in V((x))$.

	\textup{(b)} The first product is \textup{(a)} with $k=1$.  For the second, write
	$Y(v,x)w=\sum_{p\ge P}c_px^p$ and $G(x)=\sum_{t\ge0}A_tx^t$ with $A_t\in\End(V)$; only
	nonnegative powers occur by \eqref{eq:YL-plus-band-tail}.  The coefficient of $x^N$ in
	$\sum_{t\ge0}\sum_{p\ge P}A_tc_p\,x^{t+p}$ is the finite sum over $0\le t\le N-P$, and it
	vanishes for $N<P$.

	\textup{(c)} By \textup{(a)}, $G(x_1)w=\sum_jg_j(x_1)u_jw$ is a finite sum with
	$g_j(x_1)\in\C[[x_1]]$, so
	\[
	Y(v,x_2)G(x_1)w=\sum_jg_j(x_1)Y(v,x_2)u_jw\in V[[x_1]]((x_2)).
	\]
	With $Y(v,x_2)w=\sum_{p\ge P}c_px_2^p$, each $G(x_1)c_p$ lies in $V[[x_1]]$, so
	\[
	G(x_1)Y(v,x_2)w=\sum_{p\ge P}\bigl(G(x_1)c_p\bigr)x_2^p\in V[[x_1]]((x_2)).
	\]
	For
	$\sum_{a\ge0,\,b\ge B}c_{a,b}x_1^ax_2^b$, the coefficient of $x^N$ after the substitution is
	$\sum_{a+b=N}c_{a,b}$, a finite sum over $0\le a\le N-B$, which vanishes for $N<B$.  Hence the
	substitution is well defined and linear.  If $f\in\C[[x_1]]((x_2))$ and
	$g\in V[[x_1]]((x_2))$, then the coefficient of $x^N$ in the substitution of $fg$ and in
	$f(x,x)g(x,x)$ are both $\sum f_{a,b}g_{a',b'}$ over $a+a'+b+b'=N$, a finite sum since
	$a,a'\ge0$ and $b,b'$ are bounded below; so the substitution is multiplicative.  Comparing coefficients with \textup{(b)} identifies the
	images of the two products.
\end{proof}

We use the commutator formula \cite{LL}
\begin{equation}\label{eq:LL-comm}
\bigl[\,u^{(1)}_{\ell},Y(u^{(2)},x)\,\bigr]
=
\sum_{i\ge0}\binom{\ell}{i}x^{\ell-i}Y(u^{(1)}_iu^{(2)},x),
\qquad \ell\in\Z,
\end{equation}
where the sum is finite because $u^{(1)}_iu^{(2)}=0$ for $i\gg0$.  For $\ell\ge0$ the terms with
$i>\ell$ vanish.

For homogeneous $u\in V$, $i\ge0$, and $r\ge1$, define the \emph{regular commutator kernels}
\begin{equation}\label{eq:Fiu-plus-def}
F^+_{i,u}(x_1,x_2)
:=
\sum_{j=-2n-1}^{-1}\binom{j}{i}\,p_{j,u}(x_1)\,x_2^{\,j-i}
\;+\;
x_1^{2n+1}\sum_{j\ge0}\binom{j}{i}\,P_{j,u}(x_1)\,x_2^{\,j-i},
\end{equation}
\begin{equation}\label{eq:Fium-def}
F^+_{i,r,u}(x_1,x_2)
:=
\frac{1}{(r-1)!}\,\partial_{x_1}^{\,r-1} F^+_{i,u}(x_1,x_2).
\end{equation}
In the second sum of \eqref{eq:Fiu-plus-def} only $j\ge i$ contribute, so
$F^+_{i,u}(x_1,x_2)\in\C[[x_1]]((x_2))$.  For $j\ge0$, \eqref{eq:p-P-decomp} gives
$x^{2n+1}P_{j,u}(x)=p_{j,u}(x)-x^{-j-1}$.  Applying $\frac{1}{(r-1)!}\partial_x^{r-1}$ and using $\frac{1}{(r-1)!}\partial_x^{r-1}x^{-j-1}=\binom{-j-1}{r-1}x^{-j-r}$
and \eqref{eq:pm-Pm-decomp} gives
$\frac{1}{(r-1)!}\partial_x^{r-1}\bigl(x^{2n+1}P_{j,u}(x)\bigr)=x^{2n+2-r}P_{j,r,u}(x)$.  Hence
\begin{equation}\label{eq:Fium-explicit}
F^+_{i,r,u}(x_1,x_2)
=
\sum_{j=-2n-1}^{-1}\binom{j}{i}\,p_{j,r,u}(x_1)\,x_2^{\,j-i}
\;+\;
x_1^{2n+2-r}\sum_{j\ge0}\binom{j}{i}\,P_{j,r,u}(x_1)\,x_2^{\,j-i},
\end{equation}
with $p_{j,r,u}$ and $P_{j,r,u}$ as in Lemma~\ref{lem:p-higher-derivatives}, and
$F^+_{i,1,u}=F^+_{i,u}$.  Since $\partial_{x_1}$ preserves $\C[[x_1]]((x_2))$, also
$F^+_{i,r,u}(x_1,x_2)\in\C[[x_1]]((x_2))$; in particular, for $r>2n+2$ the product
$x_1^{2n+2-r}P_{j,r,u}(x_1)$ is a power series, being a derivative of one.

\begin{lem}[Commutators with the regular part of $Y_L$]\label{lem:comm-Yprime-plus}\label{lem:comm-Yprime-plus-deriv}
Let $u,v\in V$ be homogeneous and let $r\ge1$.  Then in
$\Hom\!\bigl(V,V[[x_1]]((x_2))\bigr)$,
\begin{align}
\biggl[\frac{\partial_{x_1}^{r-1}Y_L^+(u,x_1)}{(r-1)!},Y(v,x_2)\biggr]
&=\sum_{i\ge0}F^+_{i,r,u}(x_1,x_2)Y(u_iv,x_2),
\label{eq:comm-Yprime-plus-deriv-FY}\\
&\equiv_{\sum_{i\ge0}O_n^\circ(u_iv,V)}
\sum_{i\ge0}F^+_{i,r,u}(x_1,x_2)Y_L(u_iv,x_2).
\label{eq:comm-Yprime-plus-deriv-F}
\end{align}
After setting $x_1=x_2=x$, in $\Hom(V,V((x)))$,
\begin{align}
\biggl[\frac{\partial_x^{r-1}Y_L^+(u,x)}{(r-1)!},Y(v,x)\biggr]
&=\sum_{i\ge0}F^+_{i,r,u}(x,x)Y(u_iv,x),
\label{eq:comm-Yprime-plus-deriv-diagonal-FY}\\
&\equiv_{\sum_{i\ge0}O_n^\circ(u_iv,V)}
\sum_{i\ge0}F^+_{i,r,u}(x,x)Y_L(u_iv,x).
\label{eq:comm-Yprime-plus-deriv-diagonal}
\end{align}
\end{lem}

\begin{proof}
	By \eqref{eq:YL-plus-band-tail} and the computation preceding \eqref{eq:Fium-explicit},
	\[
	\frac{1}{(r-1)!}\partial_{x_1}^{r-1}Y_L^+(u,x_1)
	=\sum_{j\ge-2n-1}u_j\,g_j(x_1),
	\]
	where
	\[
	g_j(x_1)=
	\begin{cases}
	p_{j,r,u}(x_1),&-2n-1\le j\le-1,\\
	x_1^{2n+2-r}P_{j,r,u}(x_1),&j\ge0,
	\end{cases}
	\]
	with $g_j(x_1)\in\C[[x_1]]$.  Fix $w\in V$.  Both products in the commutator, applied to $w$,
	lie in $V[[x_1]]((x_2))$ by Lemma~\ref{lem:Yprime-plus-product}\textup{(c)}, and for each fixed
	power of $x_2$ only finitely many $j$ contribute (since $Y(v,x_2)w$ and $Y(v,x_2)u_jw$ are lower
	truncated in $x_2$, and $u_jc=0$ for $j\gg0$).  Hence the commutator may be computed termwise
	in $j$, and \eqref{eq:LL-comm} with $\ell=j$ gives
	\[
	\sum_{j\ge-2n-1}g_j(x_1)\sum_{i\ge0}\binom{j}{i}x_2^{\,j-i}\,Y(u_iv,x_2)w.
	\]
	The $i$-sum is finite, uniformly in $j$, since $u_iv=0$ for $i\gg0$.  For fixed $i$ and a fixed
	power of $x_2$, only finitely many $j$ contribute, because $j\ge-2n-1$ and $Y(u_iv,x_2)w$ is
	lower truncated.  Interchanging the two sums and using \eqref{eq:Fium-explicit} gives
	\eqref{eq:comm-Yprime-plus-deriv-FY}.

	For \eqref{eq:comm-Yprime-plus-deriv-F}, Proposition~\ref{prop:YL-On-truncation}\textup{(3)}
	applied to the homogeneous vectors $u_iv$ gives
	\[
	Y(u_iv,x_2)\equiv_{O_n^\circ(u_iv,V)}Y_L(u_iv,x_2);
	\]
	multiply by the scalar series
	$F^+_{i,r,u}(x_1,x_2)$ and sum over the finitely many $i$ with $u_iv\ne0$.  The diagonal
	identities follow by applying the substitution of
	Lemma~\ref{lem:Yprime-plus-product}\textup{(c)}, which is linear, compatible with
	multiplication by $F^+_{i,r,u}(x_1,x_2)\in\C[[x_1]]((x_2))$, and sends each coefficient to a
	finite sum of coefficients, so it preserves congruences.
\end{proof}

\begin{lem}[Explicit diagonal kernel]\label{lem:Cium-YL}
	Let $u\in V$ be homogeneous, $i\ge0$, and $r\ge1$. Then
	\begin{equation}\label{eq:Fium-plus-diag}
	F_{i,r,u}^{+}(x,x)
	= \sum_{j=-2n-1}^{-1}\binom{j}{i}\,p_{j,r,u}(x)\,x^{\,j-i}
	\;+\; x^{2n+2-r-i}\sum_{k\ge0}\binom{k}{i}\,P_{k,r,u}(x)\,x^{k},
	\end{equation}
	with \(p_{j,r,u}(x)\) and \(P_{k,r,u}(x)\) as in
	Lemma~\ref{lem:p-higher-derivatives}. If $0\le\wt u+n\le2n+1$, the second
	sum vanishes.
\end{lem}

\begin{proof}
	Set $x_1=x_2=x$ in \eqref{eq:Fium-explicit}. If $0\le\wt u+n\le2n+1$, then
	$\wt u+n\le2n+k+1$ for every $k\ge0$, so $P_{k,r,u}=0$ by
	Lemma~\ref{lem:p-higher-derivatives}\textup{(ii)}.
\end{proof}

\subsection{The one-step identity and one-sided iterates}

\begin{lem}[One-step truncated identity]\label{lem:one-step-general}\label{cor:one-step-YL-minimal}
Let $u,v\in V$ be homogeneous, let $r\ge1$, and put
\[
U_L=O_n^\circ(u,V)+O_n^\circ(v,V)+\sum_{i\ge0}O_n^\circ(u_iv,V).
\]
Here $Y_L(u_{-r}\mathbf1,x)$ is the derivative field of
Convention~\ref{conv:descendant-derivative}.  In $\Hom(V,V((x)))$,
\begin{equation}\label{eq:one-step-YL-U}
Y(u_{-r}v,x)\equiv_{U_L}
\sum_{i\ge0}F^+_{i,r,u}(x,x)Y_L(u_iv,x)
 +Y_L(v,x)Y_L(u_{-r}\mathbf1,x).
\end{equation}
\end{lem}
\begin{proof}
First we prove the smaller-modulus identity
\begin{equation}\label{eq:one-step-YL-expanded}
	Y(u_{-r}v,x)
	\;\equiv_{\,O_n^\circ(u,V)\,}\;
	\sum_{i\ge0} F^+_{i,r,u}(x,x)\,Y(u_i v,x)\;+\;Y(v,x)\,Y_L(u_{-r}\mathbf1,x).
	\end{equation}
	Fix $z\in V$.  All products below are applied to $z$, and they are well defined by
	Lemma~\ref{lem:Yprime-plus-product}.  By the $L(-1)$--derivative property,
	$Y(u_{-r}\mathbf1,x)=\frac{1}{(r-1)!}\partial_x^{r-1}Y(u,x)$, and $\partial_x$ commutes with
	taking regular and singular parts, so
	$Y^{\pm}(u_{-r}\mathbf1,x)=\frac{1}{(r-1)!}\partial_x^{r-1}Y^{\pm}(u,x)$.  By
	Proposition~\ref{prop:YL-On-truncation}\textup{(2)}, $Y_L^-(u,x)=Y^-(u,x)$ and
	$Y_L^+(u,x)=Y^+(u,x)+\Delta(u,x)$.  Finally $u_{-r}v=(u_{-r}\mathbf1)_{-1}v$, so the
	normal-ordered product formula $Y(a_{-1}b,x)=Y^+(a,x)Y(b,x)+Y(b,x)Y^-(a,x)$ \cite{LL}
	applies with $a=u_{-r}\mathbf1$ and $b=v$.  Therefore
	\begin{align*}
	Y(u_{-r}v,x)
	&=Y^+(u_{-r}\mathbf1,x)\,Y(v,x)+Y(v,x)\,Y^-(u_{-r}\mathbf1,x)\\
	&=\tfrac{1}{(r-1)!}\partial_x^{r-1}Y^+(u,x)\,Y(v,x)
	+Y(v,x)\,\tfrac{1}{(r-1)!}\partial_x^{r-1}Y_L^-(u,x)\\
	&\equiv_{O_n^\circ(u,V)}\tfrac{1}{(r-1)!}\partial_x^{r-1}Y_L^+(u,x)\,Y(v,x)
	+Y(v,x)\,\tfrac{1}{(r-1)!}\partial_x^{r-1}Y_L^-(u,x)\\
	&=\Bigl[\tfrac{1}{(r-1)!}\partial_x^{r-1}Y_L^+(u,x),\,Y(v,x)\Bigr]
	+Y(v,x)\,\tfrac{1}{(r-1)!}\partial_x^{r-1}Y_L(u,x)\\
	&=\sum_{i\ge0}F^+_{i,r,u}(x,x)\,Y(u_iv,x)+Y(v,x)\,Y_L(u_{-r}\mathbf1,x).
	\end{align*}
	The third line is the only replacement, and it is a leftmost replacement.  The difference of
	the third and second lines is $\frac{1}{(r-1)!}\bigl(\partial_x^{r-1}\Delta(u,x)\bigr)Y(v,x)z$.
	Write $Y(v,x)z=\sum_{p\ge P}c_px^p$.  Since $\Delta(u,x)$ has only nonnegative powers of $x$
	(Proposition~\ref{prop:YL-On-truncation}\textup{(3)}), the coefficient of $x^M$ in this
	difference is a finite sum, over $P\le p\le M$, of coefficients of
	$\partial_x^{r-1}\Delta(u,x)c_p$; each is a scalar multiple of a coefficient of
	$\Delta(u,x)c_p$, hence lies in $O_n^\circ(u,V)$.  The fourth line is $AB=[A,B]+BA$ together
	with $Y_L^++Y_L^-=Y_L$.  The fifth line is \eqref{eq:comm-Yprime-plus-deriv-diagonal-FY}
	together with \eqref{eq:descendant-derivative-convention}.  This proves
	\eqref{eq:one-step-YL-expanded}.  The truncated field of the vector $u_{-r}\mathbf1$ is never
	used.

Put $U_L^*=O_n^\circ(u,V)+\sum_{i\ge0}O_n^\circ(u_iv,V)$.  The intermediate identity is
\begin{equation}\label{eq:one-step-YL-Ustar}
	Y(u_{-r}v,x)
	\;\equiv_{\,U_L^*\,}\;
	\sum_{i\ge0} F^+_{i,r,u}(x,x)\,Y_L(u_i v,x)\;+\;Y(v,x)\,Y_L(u_{-r}\mathbf1,x).
\end{equation}
	Indeed, $u_iv=0$ for $i\gg0$, each
	$F^+_{i,r,u}(x,x)$ is a scalar series, and
	$Y(u_iv,x)z\equiv_{O_n^\circ(u_iv,V)}Y_L(u_iv,x)z$ by
	Proposition~\ref{prop:YL-On-truncation}\textup{(3)}.  Finally, since $U_L=U_L^*+O_n^\circ(v,V)$,
	for \eqref{eq:one-step-YL-U} replace
	the leftmost factor $Y(v,x)$ in $Y(v,x)Y_L(u_{-r}\mathbf1,x)z$: by
	Lemma~\ref{lem:Yprime-plus-product}\textup{(a)} the vector $Y_L(u_{-r}\mathbf1,x)z$ is a finite
	sum of terms $f(x)y$ with $f(x)\in\C((x))$ and $y\in V$, and
	$Y(v,x)y\equiv_{O_n^\circ(v,V)}Y_L(v,x)y$.
\end{proof}

\begin{prop}[One-sided iterated expansion]\label{prop:one-sided-iterate}\label{cor:one-sided-iterate-YL}
	Let $\ell\ge2$, let $u^{(1)},\dots,u^{(\ell)}\in V$ be homogeneous, and let
	$r_1,\dots,r_\ell\ge1$.  Set
	\[
	w^{(s)}:=u^{(s)}_{-r_s}u^{(s+1)}_{-r_{s+1}}\cdots u^{(\ell)}_{-r_\ell}\mathbf1,
	\qquad w:=w^{(1)}.
	\]
	Each $Y_L(u^{(s)}_{-r_s}\mathbf1,x)$ below is the derivative field of
	Convention~\ref{conv:descendant-derivative}.  Set
	\[
	\mathcal U_\ell
	:=
	\sum_{s=1}^{\ell}O_n^\circ(u^{(s)},V)
	+
	\sum_{s=1}^{\ell-1}\ \sum_{i\ge0} O_n^\circ\!\bigl(u^{(s)}_i w^{(s+1)},V\bigr).
	\]
	Then in $\Hom(V,V((x)))$,
		\begin{equation}\label{eq:general-truncated-iterate-onesided-YL}
	\begin{aligned}
	Y(w,x)\;\equiv_{\mathcal U_\ell}\;&
	\sum_{i\ge0}F^+_{i,r_1,u^{(1)}}(x,x)\,
	Y_L\!\bigl(u^{(1)}_i w^{(2)},x\bigr)
	\\
	&+\;
	\sum_{s=2}^{\ell-1}\ \sum_{i\ge0}
	F^+_{i,r_s,u^{(s)}}(x,x)\,
	Y_L\!\bigl(u^{(s)}_i w^{(s+1)},x\bigr)\,
	Y_L\!\bigl(u^{(s-1)}_{-r_{s-1}}\mathbf1,x\bigr)\cdots
	Y_L\!\bigl(u^{(1)}_{-r_1}\mathbf1,x\bigr)
	\\
	&+\;
	Y_L\!\bigl(u^{(\ell)}_{-r_\ell}\mathbf1,x\bigr)\cdots
	Y_L\!\bigl(u^{(1)}_{-r_1}\mathbf1,x\bigr).
	\end{aligned}
	\end{equation}
\end{prop}

\begin{proof}
Put $\mathcal U_\ell^{(0)}=\sum_{s=1}^{\ell}O_n^\circ(u^{(s)},V)$.
We first prove the smaller-modulus identity
\begin{equation}\label{eq:general-truncated-iterate-onesided-YL-Y}
	\begin{aligned}
	Y(w,x)\;\equiv_{\mathcal U_\ell^{(0)}}\;&
	\sum_{i\ge0}F^+_{i,r_1,u^{(1)}}(x,x)\,
	Y\!\bigl(u^{(1)}_i w^{(2)},x\bigr)
	\\
	&+\;
	\sum_{s=2}^{\ell-1}\ \sum_{i\ge0}
	F^+_{i,r_s,u^{(s)}}(x,x)\,
	Y\!\bigl(u^{(s)}_i w^{(s+1)},x\bigr)\,
	Y_L\!\bigl(u^{(s-1)}_{-r_{s-1}}\mathbf1,x\bigr)\cdots
	Y_L\!\bigl(u^{(1)}_{-r_1}\mathbf1,x\bigr)
	\\
	&+\;
	Y_L\!\bigl(u^{(\ell)}_{-r_\ell}\mathbf1,x\bigr)\cdots
	Y_L\!\bigl(u^{(1)}_{-r_1}\mathbf1,x\bigr).
	\end{aligned}
	\end{equation}

	Write $\Pi_s(x):=Y_L\!\bigl(u^{(s)}_{-r_s}\mathbf1,x\bigr)\cdots
	Y_L\!\bigl(u^{(1)}_{-r_1}\mathbf1,x\bigr)$ for $s\ge1$.  Fix $z\in V$; all products are applied
	to $z$ and are well defined by Lemma~\ref{lem:Yprime-plus-product}\textup{(a)}.

	We prove \eqref{eq:general-truncated-iterate-onesided-YL-Y} by induction on $\ell$.  For
	$\ell=2$, apply \eqref{eq:one-step-YL-expanded} to $Y(u^{(1)}_{-r_1}w^{(2)},x)$ with
	$w^{(2)}=u^{(2)}_{-r_2}\mathbf1$, modulo $O_n^\circ(u^{(1)},V)$.  In the product term
	$Y(w^{(2)},x)\Pi_1(x)z$, the vector $\Pi_1(x)z$ is a finite sum of terms $f(x)y$, and
	\eqref{eq:Y-descendants-via-YL-derivative} replaces the leftmost factor $Y(w^{(2)},x)$ by the
	derivative field $Y_L(u^{(2)}_{-r_2}\mathbf1,x)$ modulo $O_n^\circ(u^{(2)},V)$.  This gives
	\eqref{eq:general-truncated-iterate-onesided-YL-Y} for $\ell=2$.

	Let $\ell\ge3$ and assume \eqref{eq:general-truncated-iterate-onesided-YL-Y} for words of length
	$\ell-1$.  By \eqref{eq:one-step-YL-expanded},
	\[
	Y(w^{(1)},x)\equiv_{O_n^\circ(u^{(1)},V)}
	\sum_{i\ge0}F^+_{i,r_1,u^{(1)}}(x,x)\,Y(u^{(1)}_i w^{(2)},x)
	\;+\;Y(w^{(2)},x)\,\Pi_1(x).
	\]
	Apply the induction hypothesis, for the word $w^{(2)}$ built from $u^{(2)},\dots,u^{(\ell)}$, to
	the leftmost factor $Y(w^{(2)},x)$ of $Y(w^{(2)},x)\Pi_1(x)z$.  This is a leftmost replacement:
	$\Pi_1(x)z$ is a finite sum of terms $f(x)y$ with $f(x)\in\C((x))$ and $y\in V$, and the
	hypothesis applies to each $y$ modulo $\sum_{s=2}^{\ell}O_n^\circ(u^{(s)},V)$.  Multiplying the
	result on the right by $\Pi_1(x)$ produces the terms $s=2,\dots,\ell-1$ and the final product of
	\eqref{eq:general-truncated-iterate-onesided-YL-Y}, with total modulus $\mathcal U_\ell^{(0)}$.

	Finally, \eqref{eq:general-truncated-iterate-onesided-YL} follows from
	\eqref{eq:general-truncated-iterate-onesided-YL-Y}: in each term, $Y(u^{(s)}_iw^{(s+1)},x)$ is
	the leftmost factor, $\Pi_{s-1}(x)z$ (or $z$ itself for $s=1$) is a finite sum of terms $f(x)y$,
	and, by Proposition~\ref{prop:YL-On-truncation}\textup{(3)},
	\[
	Y(u^{(s)}_iw^{(s+1)},x)y\equiv_{O_n^\circ(u^{(s)}_iw^{(s+1)},V)}Y_L(u^{(s)}_iw^{(s+1)},x)y.
	\]  Summing over $s$ and the finitely many
	nonzero $u^{(s)}_iw^{(s+1)}$ gives the modulus $\mathcal U_\ell$.
\end{proof}

\section{Replacement residues and finite-length circle subspaces}\label{sec:finite-length}

Throughout this section we fix $n\in\N$.

 \begin{defn}[Strong generating set]\label{def:strong-generating-set}
 	Let \(V\) be a vertex operator algebra and let \(S\subseteq V\) be a subset.
 	Write \(S=\{u^{(i)}\}_{i\in I}\).
 	We say that \(S\) \emph{strongly generates} \(V\) if \(V\) is linearly spanned by vectors of the form
 	\begin{equation}\notag
 	u^{(i_1)}_{-m_1}\,u^{(i_2)}_{-m_2}\cdots u^{(i_r)}_{-m_r}\,\mathbf{1},
 	\end{equation}
 	where \(r\ge 0\), \(i_j\in I\), and \(m_j\in\Z_{\ge 1}\) for all \(j\).
 \end{defn}

\subsection{Replacement residues}

\begin{defn}[Residues attached to a replacement field]\label{def:Rmk-replacement}
	Fix $n\in\N$ and let $U\subseteq O_n^\circ(V)$ be a subspace.
	Let $v\in V$ be homogeneous (e.g.\ $v=s^{(1)}_{-r_1}\cdots s^{(\ell)}_{-r_\ell}\mathbf1$ with
	$s^{(j)}$ homogeneous), and let
	\[
	\widehat Y(v,x)\in\Hom\!\bigl(V,V((x))\bigr)
	\]
	be any formal series such that
	\begin{equation}\label{eq:Y-replaced-mod-U}
	Y(v,x)\ \equiv_U\ \widehat Y(v,x)
	\qquad\text{in }\Hom\!\bigl(V,V((x))\bigr)
	\end{equation}
	in the sense of Definition~\ref{def:W-congruence}\textup{(3)}. Applying the same residue kernel to \eqref{eq:Y-replaced-mod-U} turns a field-level replacement congruence
	into congruences between circle-type generators, producing $U$--reduced relations in $O_n^\circ(V)$.
	For integers $m,k\in\N$ with $m\ge k\ge0$ and $z\in V$, define
	\begin{equation}\label{eq:Rmk-replacement-def}
	v\,R^{n,\widehat Y}_{m,k}\,z
	\;:=\;
	\Res_x \frac{(1+x)^{\wt v+n+k}}{x^{m+2n+2}}\;\widehat Y(v,x)z.
	\end{equation}
	When $\widehat Y(v,x)=Y(v,x)$ this recovers $v\,R^n_{m,k}\,z$ from \eqref{eq:Rmk-def}.
\end{defn}
\begin{prop}[Replacement residues lie in $O_n^\circ(V)$]\label{prop:Rmk-replacement-in-On}
	Keep the notation of Definition~\ref{def:Rmk-replacement}.
	Then for all $m\ge k\ge0$ and $z\in V$ one has
	\begin{equation}\label{eq:Rmk-replacement-diff}
	v\,R^{n,\widehat Y}_{m,k}\,z
	\;\equiv_U\;
	v\,R^n_{m,k}\,z.
	\end{equation}
	Consequently,
	\begin{equation}\label{eq:Rmk-replacement-membership}
	v\,R^{n,\widehat Y}_{m,k}\,z\in O_n^\circ(V).
	\end{equation}
\end{prop}
\begin{proof}
Multiply $\bigl(\widehat Y(v,x)-Y(v,x)\bigr)z\in U((x))$ by the scalar kernel
and take $\Res_x$; this gives \eqref{eq:Rmk-replacement-diff}. Membership
follows from Lemma~\ref{Zhu-lemma} and $U\subseteq O_n^\circ(V)$.
\end{proof}

\subsection{Finite-length circle subspaces and the finite-length conjecture}

\begin{defn}[Finite-length circle-relation subspaces]\label{def:OnN-SV}
Fix $n\in\N$ and a finite homogeneous subset $S\subset V$.
For $N\ge1$, let $\mathcal P_{\le N}(S)$ consist of the vacuum words
\begin{equation}\label{eq:finite-length-vacuum-words}
w=s^{(1)}_{-m_1}\cdots s^{(r)}_{-m_r}\mathbf1,
\qquad 1\le r\le N,\quad s^{(j)}\in S,\quad
m_1,\ldots,m_{r-1}\in\Z,\quad m_r\ge1.
\end{equation}
Define
\begin{equation}\label{eq:OnNSV-def}
O_n^\circ(N,S,V)
:=\Span_\C\{wR^n_{m,k}z:\ w\in\mathcal P_{\le N}(S),\ z\in V,
\ m\ge k\ge0\}\subseteq O_n^\circ(V).
\end{equation}
The containment follows from Lemma~\ref{Zhu-lemma}.
The plus subspace is
\begin{equation}\label{eq:OnNSV-plus-def}
O_n^\circ(N,S,V)^+
:=\Span_\C\{wR^n_{m,k}z:\ z\in V,\ m\ge k\ge0,
\ w\text{ as specified below}\},
\end{equation}
where $w$ either has length at most $N-1$, or has length $N$ in
\eqref{eq:finite-length-vacuum-words} with $m_j\le0$ for at least one
$j<N$. Thus
\begin{equation}\label{eq:circle-length-inclusions}
O_n^\circ(N-1,S,V)\subseteq O_n^\circ(N,S,V)^+
\subseteq O_n^\circ(N,S,V)\qquad(N\ge2).
\end{equation}
If $S$ strongly generates $V$, then
\begin{equation}\label{eq:circle-length-exhaustion}
\bigcup_{N\ge1}O_n^\circ(N,S,V)=O_n^\circ(V),
\end{equation}
because every vector of $V$ is a finite linear combination of regular
vacuum words and the vacuum slice is zero.
\end{defn}

For words in letters of $S$, the correction terms of
Proposition~\ref{prop:one-sided-iterate} produce residues in
$O_n^\circ(N,S,V)^+$; this is Theorem~\ref{thm:correction-residues-plus}
below.

\begin{defn}[Auxiliary-degree hypothesis]\label{def:auxiliary-degree}
Let $S$ be a finite homogeneous strong generating set of $V$.
We say that $S$ satisfies the auxiliary-degree hypothesis if there is
a function $d:S\to\Z_{\ge0}$ such that every singular product
$a_jb$, $a,b\in S$, $j\ge0$, has a finite expansion
\begin{equation}\label{eq:auxiliary-degree-expansion}
a_jb=\sum_\rho c_\rho\,
t^{(\rho,1)}_{-r_{\rho,1}}\cdots
t^{(\rho,\ell_\rho)}_{-r_{\rho,\ell_\rho}}\mathbf1,
\qquad t^{(\rho,\mu)}\in S,\quad r_{\rho,\mu}\ge1,
\end{equation}
in which each nonzero summand has the conformal weight of $a_jb$ and
satisfies
\begin{equation}\label{eq:auxiliary-degree-drop}
\sum_{\mu=1}^{\ell_\rho}d(t^{(\rho,\mu)})\le d(a)+d(b)-1.
\end{equation}
The empty word is allowed and has degree zero. The auxiliary degrees
do not replace the conformal weights in the residue kernels.
\end{defn}

\begin{rem}[Relation to good increasing filtrations]\label{rem:auxiliary-degree-Li}
For positive assigned degrees and a compatible decomposition of the
generating subspace, this is the generator condition in Li's
good increasing filtration construction \cite[Theorem~4.6]{Li}.
Here degree-zero generators are also allowed. The hypothesis concerns
expansions in the specified set $S$; the existence of an unrelated good
filtration does not by itself verify \eqref{eq:auxiliary-degree-drop}.
If all generators have nonnegative conformal weight, one can take
$d(s)=\wt s$: the weight of a regular word is the sum of the generator
weights plus $\sum_\mu(r_{\rho,\mu}-1)$, whereas
$\wt(a_jb)=\wt a+\wt b-j-1$.
\end{rem}

By Remark~\ref{rem:auxiliary-degree-Li}, the auxiliary-degree hypothesis holds, with
$d(s)=\wt s$, whenever every element of $S$ has nonnegative weight.  In particular it holds
for every finite homogeneous strong generating set of an $\N$-graded vertex operator algebra.

\begin{conj}[Finite length under the auxiliary-degree hypothesis]
\label{conj:finite-length-zhu-relation}\label{conj:auxiliary-finite-length}
Let $n\ge1$ and let $S$ satisfy Definition~\ref{def:auxiliary-degree}.
Then
\begin{equation}\label{eq:auxiliary-finite-length}
O_n^\circ(V)=O_n^\circ(n+1,S,V).
\end{equation}
In particular,
\begin{equation}\label{eq:auxiliary-Zhu-finite-length}
O_n(V)=O^L(V)+O_n^\circ(n+1,S,V).
\end{equation}
\end{conj}
The hypothesis can fail only when $S$ contains elements of negative weight.
For $n\ge1$, Conjecture~\ref{conj:finite-length-zhu-relation} is proved in
\cite[Theorem~4.2]{Part3}.

\subsection{First reductions}

We now record the first reduction results for the subspaces $O_n^\circ(N,S,V)$
(Definition~\ref{def:OnN-SV}).

\begin{lem}[An $N$-iterate expansion via translation]
	\label{lem:triple-iterate-derivative-expansion}
	Let $N\ge 2$.
	Let $u^{(1)},\dots,u^{(N)}\in V$.
	Fix integers $q_1,\dots,q_{N-1}\in\Z$ and fix $q_N\in\N$ with $q_N\ge 1$.
	Then
	\begin{equation}\label{eq:N-iterate-step1}
	\begin{aligned}
	u^{(1)}_{q_1}\cdots u^{(N-1)}_{q_{N-1}}\,u^{(N)}_{-q_N}\mathbf1
	&=
	\sum_{j=0}^{q_N-1}
	\binom{q_{N-1}}{j}\,
	\frac{1}{(q_N-1-j)!} \\
	&\qquad\cdot
	u^{(1)}_{q_1}\cdots u^{(N-2)}_{q_{N-2}}\,
	L(-1)^{q_N-1-j}\Bigl(u^{(N-1)}_{q_{N-1}-j}\,u^{(N)}\Bigr).
	\end{aligned}
	\end{equation}
	Moreover, commuting $u^{(1)}_{q_1},\dots,u^{(N-2)}_{q_{N-2}}$ past
	$L(-1)^{q_N-1-j}$ gives
	\begin{equation}\label{eq:N-iterate-step2}
	\begin{aligned}
	&u^{(1)}_{q_1}\cdots u^{(N-1)}_{q_{N-1}}\,u^{(N)}_{-q_N}\mathbf1 \\
	&\qquad=
	\sum_{j=0}^{q_N-1}\;
	\sum_{\substack{i_1,\dots,i_{N-2}\in\N\\ i_1+\cdots+i_{N-2}\le q_N-1-j}}
	\binom{q_{N-1}}{j}\,
	\Biggl(\prod_{p=1}^{N-2}\binom{q_p}{i_p}\Biggr)\,
	\frac{1}{\bigl(q_N-1-j-(i_1+\cdots+i_{N-2})\bigr)!} \\
	&\qquad\qquad\qquad\cdot
	L(-1)^{q_N-1-j-(i_1+\cdots+i_{N-2})}
	\Bigl(u^{(1)}_{q_1-i_1}\cdots u^{(N-2)}_{q_{N-2}-i_{N-2}}\,
	u^{(N-1)}_{q_{N-1}-j}\,u^{(N)}\Bigr).
	\end{aligned}
	\end{equation}
\end{lem}

\begin{proof}
Use the creation property
$u^{(N)}_{-q_N}\mathbf1=L(-1)^{q_N-1}u^{(N)}/(q_N-1)!$.
Translation covariance gives $a_mL(-1)=L(-1)a_m+m a_{m-1}$;
induction on $t$ yields, for $a\in V$, $m\in\Z$, and $t\in\N$,
\begin{equation}\label{eq:mode-commute-L-1}
	a_m\,L(-1)^t
	=
	\sum_{j=0}^{t}
	\binom{t}{j}\,
	m(m-1)\cdots(m-j+1)\,
	L(-1)^{t-j}\,a_{m-j}.
	\end{equation}
where the empty product is $1$. Apply \eqref{eq:mode-commute-L-1} with
$a=u^{(N-1)}$, $m=q_{N-1}$, $t=q_N-1$, and use
\[
\frac{\binom{q_N-1}{j}\,q_{N-1}(q_{N-1}-1)\cdots(q_{N-1}-j+1)}{(q_N-1)!}
=\frac{\binom{q_{N-1}}j}{(q_N-1-j)!}.
\]
Left multiplication by the preceding modes proves \eqref{eq:N-iterate-step1}.
For \eqref{eq:N-iterate-step2}, put $t=q_N-1-j$ and apply
\eqref{eq:mode-commute-L-1} successively to the preceding modes, from right to left.
For $i_1+\cdots+i_{N-2}\le t$, the coefficient after division by $t!$ is
\[
\begin{aligned}
&\frac1{t!}\frac{t!}{i_1!\cdots i_{N-2}!\,(t-i_1-\cdots-i_{N-2})!}
\prod_{p=1}^{N-2}q_p(q_p-1)\cdots(q_p-i_p+1)\\
&\qquad=\frac{\prod_{p=1}^{N-2}\binom{q_p}{i_p}}{(t-i_1-\cdots-i_{N-2})!}.
\end{aligned}
\]
The remaining operator is
$L(-1)^{t-i_1-\cdots-i_{N-2}}u^{(1)}_{q_1-i_1}\cdots u^{(N-2)}_{q_{N-2}-i_{N-2}}$.
Multiplying by $\binom{q_{N-1}}j$ and substituting $t=q_N-1-j$
gives \eqref{eq:N-iterate-step2}.
\end{proof}

\begin{lem}[Expanding an $N$-iterate vacuum word against $R^{n}_{m,k}$]
	\label{lem:Niterate-word-Rmk-in-generators}
	Let $N\ge 2$. Let $u^{(1)},\dots,u^{(N)}\in V$ be homogeneous and let $z\in V$.
	Fix $n\in\N$ and $m,k\in\Z_{\ge0}$.
	Fix integers $q_1,\dots,q_{N-1}\in\Z$ and $q_N\in\N$ with $q_N\ge 1$.
	Set
	\[
	t:=q_N-1-j-(i_1+\cdots+i_{N-2})
	\qquad(\text{so }t\in\N\text{ on the summation range}).
	\]
	Then
	\begin{equation}\label{eq:Niterate-word-Rmk-in-generators}
	\begin{aligned}
	&\Bigl(u^{(1)}_{q_1}\cdots u^{(N-1)}_{q_{N-1}}\,u^{(N)}_{-q_N}\mathbf1\Bigr)\,R^{n}_{m,k}z \\
	&\quad=
	\sum_{j=0}^{q_N-1}
	\sum_{\substack{i_1,\dots,i_{N-2}\in\N\\ i_1+\cdots+i_{N-2}\le q_N-1-j}}
	\binom{q_{N-1}}{j}\,
	\Biggl(\prod_{p=1}^{N-2}\binom{q_p}{i_p}\Biggr)
	\\
	&\qquad\cdot
	\sum_{m'=m}^{m+t}
	\Biggl(
	\sum_{a=0}^{t-(m'-m)}
	(-1)^a\,
	\binom{n+k+\wt u^{(1)}+\cdots+\wt u^{(N)}-(q_1+\cdots+q_{N-1})+q_N-N}{a}
	\\
	&\qquad\qquad\qquad\qquad\cdot
	\binom{m+2n+t+1-a}{t-a}\,
	\binom{t-a}{m'-m}
	\Biggr)\;
	\Bigl(U_{j,\mathbf i}\,R^{n}_{m',k}z\Bigr),
	\end{aligned}
	\end{equation}
	where
	\[
	U_{j,\mathbf i}
	:=
	u^{(1)}_{q_1-i_1}\cdots u^{(N-2)}_{q_{N-2}-i_{N-2}}\,
	u^{(N-1)}_{q_{N-1}-j}\,u^{(N)}\in V.
	\]
\end{lem}

\begin{proof}
	Multiply \eqref{eq:N-iterate-step2} on the right by $R^{n}_{m,k}z$. With
	$t=q_N-1-j-(i_1+\cdots+i_{N-2})$, each summand is a multiple of
	$\frac{1}{t!}\bigl(L(-1)^t U_{j,\mathbf i}\bigr)R^{n}_{m,k}z
	=\bigl((U_{j,\mathbf i})_{-t-1}\mathbf1\bigr)R^n_{m,k}z$, to which
	Lemma~\ref{lem:ur1-Rmk-change-of-basis} applies with $r=t+1$ and
	$u=U_{j,\mathbf i}$. Its binomial
	$\binom{\wt U_{j,\mathbf i}+n+k+t}{a}$ is the one displayed in
	\eqref{eq:Niterate-word-Rmk-in-generators}, because
	$\wt(x_my)=\wt x+\wt y-m-1$ gives
	\[
	\wt U_{j,\mathbf i}+t
	=
	\wt u^{(1)}+\cdots+\wt u^{(N)}-(q_1+\cdots+q_{N-1})+q_N-N,
	\]
	independently of $j$ and $\mathbf i$.
\end{proof}

\begin{lem}[Circle-subspace reduction for $u_i(v_{-r}\mathbf 1)$]
	\label{lem:On-ui-vk1-reduction}
	Fix $n\in\N$ and let $u,v\in V$ be homogeneous.  Fix $r\ge 1$ and $i\in\Z$.
	\begin{enumerate}
		\item[(a)] If $i\ge 0$, then
		\[
		O_n^\circ\!\bigl(u_i(v_{-r}\mathbf 1),V\bigr)
		\ \subseteq\
		\sum_{t\ge 0} O_n^\circ(u_t v,V).
		\]
		\item[(b)] If $i<0$, then
		\[
		O_n^\circ\!\bigl(u_i(v_{-r}\mathbf 1),V\bigr)
		\ \subseteq\
		\sum_{t\le -1} O_n^\circ(u_t v,V).
		\]
	\end{enumerate}
\end{lem}

\begin{proof}
	By Lemma~\ref{lem:Niterate-word-Rmk-in-generators} with $N=2$,
	$(u^{(1)},u^{(2)})=(u,v)$, $q_1=i$ and $q_2=r$, each residue
	$\bigl(u_i(v_{-r}\mathbf 1)\bigr)R^n_{m,k}z$ is a combination of residues
	$(u_{i-j}v)R^n_{m',k}z$ with $0\le j\le r-1$, with coefficient containing
	$\binom ij$. If $i\ge0$, the factor $\binom ij$ vanishes for $j>i$, so
	$i-j\ge0$; if $i<0$, then $i-j\le-1$.
\end{proof}

\begin{cor}[First reduction for $O_n^\circ(N,S,V)$: $k=0$ and last mode $-1$]\label{cor:OnNSV-first-reduction}
	Fix $n\in\N$ and a finite homogeneous subset $S\subset V$, and let $N\ge1$.
	Recall $O_n^\circ(N,S,V)$ from Definition~\ref{def:OnN-SV}.
	With notation as in Definition~\ref{def:OnN-SV}, define the subset of vacuum words whose \emph{last} vacuum mode is equal to $-1$ by
	\[
	\mathcal P^{(-1)}_{\le N}(S)
	:=
	\Bigl\{
	w=s^{(1)}_{-m_1}\cdots s^{(r-1)}_{-m_{r-1}}\,s^{(r)}_{-1}\mathbf1
	\ \Big|\
	1\le r\le N,\ s^{(j)}\in S,\ m_1,\dots,m_{r-1}\in\Z
	\Bigr\}.
	\]
	Then
	\[
	O_n^\circ(N,S,V)
	=
	\Span_\C\Bigl\{
	w\,R^n_{m,0}z\ \Big|\ w\in\mathcal P^{(-1)}_{\le N}(S),\ m\in\Z_{\ge0},\ z\in V
	\Bigr\}.
	\]
\end{cor}

\begin{proof}
	By Lemma~\ref{Zhu-lemma} we may take $k=0$. A one-letter word
	$s_{-m_1}\mathbf1$ is handled by Lemma~\ref{lem:ur1-Rmk-change-of-basis}.
	For $r\ge2$ letters, Lemma~\ref{lem:Niterate-word-Rmk-in-generators} with
	$q_p=-m_p$ ($p<r$) and $q_r=m_r$ expresses the residue through residues of
	the words $U_{j,\mathbf i}=s^{(1)}_{q_1-i_1}\cdots s^{(r-2)}_{q_{r-2}-i_{r-2}}\,s^{(r-1)}_{q_{r-1}-j}\,s^{(r)}_{-1}\mathbf1$,
	which lie in $\mathcal P^{(-1)}_{\le N}(S)$.
\end{proof}

The quadratic relations need separate treatment. For $i\ge0$ the
coefficients $(u_iv)_j$, $j\ge-2n-1$, are finite sums of commutators
$[u_{i-p},v_{j+p}]$, $0\le p\le i$, which involve only modes with indices at
least $-2n-1$. For $r\ge1$ the modes of $u_{-r}v$ in general expand into
products with deeper modes, so $Y_L(u_{-r}v,x)$ is not expanded directly; the
one-step identity \eqref{eq:one-step-YL-U} is used instead.

\begin{lem}[Quadratic reduction for $O_n^\circ(2,\{u,v\},V)$]\label{lem:On2-cutoff-reduction}
	Fix $n\in\N$, let $V$ be a vertex operator algebra, and let
	$u,v\in V$ be homogeneous.  Set $S=\{u,v\}$.  Put
	\[
	\Pi=\{(u,u),(u,v),(v,v)\}.
	\]
	Let $U$ be the linear subspace generated by the circle-type relations coming from
	$u$, $v$, and the singular iterates attached to the three pair types in $\Pi$:
	\[
	U
	:=
	O_n^\circ(u,V)+O_n^\circ(v,V)
	+
	\sum_{(s,t)\in\Pi}\ \sum_{i\ge0}O_n^\circ(s_i t,V).
	\]
	Then
	\[
	O_n^\circ(2,\{u,v\},V)^+=U.
	\]
	Moreover, the quotient $O_n^\circ(2,\{u,v\},V)/U$ is spanned by the classes of
	relations
	\[
	(s_{-r}t)R^n_{m,0}z,
	\qquad
	(s,t)\in\Pi,\quad r\ge1,\quad m\ge0,\quad z\in V.
	\]
	In particular, after imposing the relations in $U$, the only remaining
	length-$2$ circle-type relations are the true regular quadratic iterates for the
	three ordered pair types
	\[
	u_{-r}u,\qquad u_{-r}v,\qquad v_{-r}v
	\qquad (r\ge1).
	\]
The reversed cross-pair \(v_q u\), \(q\in\Z\), contributes no additional pair
type; by skew-symmetry it is reduced to singular iterates \(u_i v\), \(i\ge0\),
and regular iterates \(u_{-r'}v\), \(r'\ge1\), up to \(L(-1)\)-descendant
reductions.
\end{lem}

\begin{proof}
	A length-one generator of the plus subspace has $w=s_{-m_1}\mathbf1$, and
	$O_n^\circ(w,V)\subseteq O_n^\circ(s,V)$ by Lemma~\ref{lem:Onu-Lminus1-inclusion}.
	A length-two generator has $w=s_it_{-k'}\mathbf1$ with $i\ge0$, and
	Lemma~\ref{lem:On-ui-vk1-reduction}\textup{(a)} gives
	$O_n^\circ(w,V)\subseteq\sum_{q\ge0}O_n^\circ(s_qt,V)$. For the reversed pair
	$(s,t)=(v,u)$ use skew-symmetry $Y(v,x)u=e^{xL(-1)}Y(u,-x)v$:
	\begin{equation}\label{eq:skew-reversed-pair}
	v_q u
	=
	\sum_{j\ge0}
	\frac{(-1)^{q+j+1}}{j!}\,
	L(-1)^j\bigl(u_{q+j}v\bigr)\qquad(q\in\Z),
	\end{equation}
	a finite sum of homogeneous vectors of weight $\wt u+\wt v-q-1$. For $q\ge0$
	all $u_{q+j}v$ are singular, and Lemma~\ref{lem:Onu-Lminus1-inclusion} gives
	$O_n^\circ(v_qu,V)\subseteq U$. Hence the plus subspace lies in $U$; the
	reverse inclusion holds because $O_n^\circ(s,V)=O_n^\circ(s_{-1}\mathbf1,V)$
	and $O_n^\circ(s_it,V)=O_n^\circ(s_it_{-1}\mathbf1,V)$ are spanned by
	generators of the plus subspace.

	For the quotient, Corollary~\ref{cor:OnNSV-first-reduction} reduces to words
	$s_{-r}t_{-1}\mathbf1=s_{-r}t$ with $k=0$, and those with $-r\ge0$ lie in $U$. For
	the reversed pair with $q=-r<0$, the terms $j\ge r$ of
	\eqref{eq:skew-reversed-pair} are $L(-1)$-descendants of singular iterates,
	hence give relations in $U$, and the terms $j<r$ are $L(-1)$-descendants of
	$u_{-(r-j)}v$. Lemma~\ref{lem:ur1-Rmk-change-of-basis} removes the powers of
	$L(-1)$ at the cost of replacing $R^n_{m,0}$ by combinations of $R^n_{m',0}$.
\end{proof}

\section{The diagonal kernel and correction residues}
\label{sec:product-commutator}
The main result of this section is the termwise correction theorem,
Theorem~\ref{thm:correction-residues-plus}. Applying the residue kernel to
the one-sided expansion splits a residue into a product piece and one
correction piece for each position of the word
(Lemma~\ref{lem:word-residue-split}). After a finite normalization of the
diagonal kernel (Lemma~\ref{lem:G-support}), every correction piece is a
finite sum of product pieces of a contracted word with fewer $Y_L$ factors
(Proposition~\ref{prop:middle-operator-convolution}). At the first position
these vanish (Corollary~\ref{prop:Rcomm-strip-vanish-main}); at later
positions an induction on the number of $Y_L$ factors identifies them as
relations of shorter words or of singular words on the original letters
(Lemma~\ref{lem:contracted-products-tracked}).

\subsection{Residue pieces of a word}
We rewrite Proposition~\ref{prop:one-sided-iterate} in the notation used
below. Let $N\ge2$, let $s^{(1)},\ldots,s^{(N)}\in V$ be homogeneous, and let
$r_1,\ldots,r_N\ge1$.  Put
\begin{equation}\label{eq:correction-word}
w^{(t)}=s^{(t)}_{-r_t}\cdots s^{(N)}_{-r_N}\mathbf1,
\qquad w=w^{(1)},\qquad
\wt w=\sum_{t=1}^{N}(\wt s^{(t)}+r_t-1),
\end{equation}
and let
\begin{equation}\label{eq:word-split-modulus}
U_w:=\sum_{q=1}^{N}O_n^\circ(s^{(q)},V)
+\sum_{t=0}^{N-2}\sum_{i\ge0}
O_n^\circ(s^{(t+1)}_iw^{(t+2)},V).
\end{equation}
Then Proposition~\ref{prop:one-sided-iterate}, with $\ell=N$, $u^{(q)}=s^{(q)}$ and summation index $s=t+1$, states that, in $\Hom(V,V((x)))$,
\begin{equation}\label{eq:one-sided-iterate}
\begin{aligned}
Y(w,x)\equiv_{U_w}{}&
\sum_{t=0}^{N-2}\sum_{i\ge0}
F^+_{i,r_{t+1},s^{(t+1)}}(x,x)\,Y_L(s^{(t+1)}_iw^{(t+2)},x)\,
Y_L(s^{(t)}_{-r_{t}}\mathbf1,x)\cdots
Y_L(s^{(1)}_{-r_1}\mathbf1,x)\\
&+Y_L(s^{(N)}_{-r_N}\mathbf1,x)\cdots
Y_L(s^{(1)}_{-r_1}\mathbf1,x).
\end{aligned}
\end{equation}
Here $t$ is the number of trailing derivative fields, and the
singular field of the summand with index $t$ sits at position $t+1$ of
$w$.
For $t=0$ the trailing product of fields is empty, and each
$Y_L(s^{(q)}_{-r_q}\mathbf1,x)$ is the derivative field of
\eqref{eq:descendant-derivative-convention}.  Each replacement in the proof of
\eqref{eq:one-sided-iterate} is made at a leftmost field.  For $N=2$ and
$r_2=1$, with $s^{(1)}=u$ and $s^{(2)}=v$, the expansion
\eqref{eq:one-sided-iterate} is the one-step identity
\eqref{eq:one-step-YL-U}, and $U_w=U_L$.

Fix $n\in\N$ and the word $w$ of \eqref{eq:correction-word}, with its
subspace $U_w$ from \eqref{eq:word-split-modulus}. We keep this displayed
presentation when naming pieces: product pieces are attached to the
ordered inputs, even if the displayed word evaluates to zero. In that
case its assigned weight is the sum in \eqref{eq:correction-word}, and
its full residue is zero.

\begin{defn}[Residue pieces]
\label{def:word-pieces}
Let $m\ge k\ge0$ and $z\in V$. The \emph{product piece} of $w$ is
\begin{equation}\label{eq:word-product-piece}
\begin{aligned}
(wR^n_{m,k}z)_{\mathrm p}
:={}&\Res_x\frac{(1+x)^{\wt w+n+k}}{x^{m+2n+2}}\\
&\quad\cdot Y_L(s^{(N)}_{-r_N}\mathbf1,x)\cdots
Y_L(s^{(1)}_{-r_1}\mathbf1,x)z.
\end{aligned}
\end{equation}
For $0\le t\le N-2$ and $i\ge0$, the \emph{correction piece}
$(wR^n_{m,k}z)_{\mathrm m_t,i}$ is
\begin{equation}\label{eq:word-correction-piece}
\begin{aligned}
(wR^n_{m,k}z)_{\mathrm m_t,i}
:={}&\Res_x\frac{(1+x)^{\wt w+n+k}}{x^{m+2n+2}}
F^+_{i,r_{t+1},s^{(t+1)}}(x,x)
Y_L(s^{(t+1)}_iw^{(t+2)},x)\\
&\quad\cdot Y_L(s^{(t)}_{-r_t}\mathbf1,x)\cdots
Y_L(s^{(1)}_{-r_1}\mathbf1,x)z.
\end{aligned}
\end{equation}
The index $t$ is the number of trailing derivative fields. For $t=0$
the trailing product is empty, that is, it is the identity operator, so
\[
(wR^n_{m,k}z)_{\mathrm m_0,i}
=\Res_x\frac{(1+x)^{\wt w+n+k}}{x^{m+2n+2}}
F^+_{i,r_1,s^{(1)}}(x,x)Y_L(s^{(1)}_iw^{(2)},x)z.
\]
Only finitely many $i$ give $s^{(t+1)}_iw^{(t+2)}\ne0$, and we put
$(wR^n_{m,k}z)_{\mathrm m_t}:=\sum_{i\ge0}(wR^n_{m,k}z)_{\mathrm m_t,i}$.
The piece $(wR^n_{m,k}z)_{\mathrm m_0}$ is the \emph{first correction}.
\end{defn}

The correction piece $(wR^n_{m,k}z)_{\mathrm m_t}$ is the residue of the
summand with index $t$ in \eqref{eq:one-sided-iterate}, whose singular
field sits at position $t+1$ of $w$. The same definition is used with
$N=1$ for a single homogeneous input $y$ of descendant order $1$; there
are then no correction pieces, and
\begin{equation}\label{eq:one-input-product-piece}
(yR^n_{M,k}z)_{\mathrm p}
=\Res_x\frac{(1+x)^{\wt y+n+k}}{x^{M+2n+2}}Y_L(y,x)z
=0\qquad(M\ge k\ge0),
\end{equation}
where the vanishing is Remark~\ref{rem:YL-residue-tautology}: the series
$(1+x)^{\wt y+n}Y_L(y,x)z$ has no powers of $x$ above $x^{2n}$, and
$(1+x)^k$ raises the top degree to at most $2n+k<M+2n+1$.

\begin{lem}[Residue split]
\label{lem:word-residue-split}
For $m\ge k\ge0$ and $z\in V$, with $U_w$ the subspace
\eqref{eq:word-split-modulus} and the pieces of
Definition~\ref{def:word-pieces},
\begin{equation}\label{eq:word-residue-split}
wR^n_{m,k}z\equiv_{U_w}
\sum_{t=0}^{N-2}(wR^n_{m,k}z)_{\mathrm m_t}
+(wR^n_{m,k}z)_{\mathrm p}.
\end{equation}
\end{lem}
\begin{proof}
Multiply \eqref{eq:one-sided-iterate}, applied to $z$, by the scalar
kernel $(1+x)^{\wt w+n+k}x^{-m-2n-2}$ and take $\Res_x$. The left side
becomes $wR^n_{m,k}z$ by \eqref{eq:Rmk-def}. The summand with index
$t$ of \eqref{eq:one-sided-iterate} becomes
$(wR^n_{m,k}z)_{\mathrm m_t}$ by \eqref{eq:word-correction-piece}, and
the last term becomes $(wR^n_{m,k}z)_{\mathrm p}$ by
\eqref{eq:word-product-piece}. Both operations preserve congruence
modulo $U_w$ (Definition~\ref{def:W-congruence}\textup{(3)}).
\end{proof}

All retained-mode products are finite after acting on a fixed
homogeneous $z$: every mode index is at least $-2n-1$, and the lower
bound on weights in $V$ bounds their sum above.  General $z$ are
finite sums of homogeneous vectors.

\subsection{A finite normalization of the diagonal kernel}

The complete diagonal kernel has a simple support bound after one
normalization.  The nonnegative-mode tails in
\eqref{eq:Fium-plus-diag} are included in this statement.

\begin{lem}[Finite normalization of the diagonal commutator kernel]
\label{lem:G-support}
For $n\in\N$, homogeneous $u\in V$, $r\ge1$, and $i\ge0$, set
\begin{equation}\label{eq:G-definition}
G^{(n)}_{i,r,u}(x):=(1+x)^{r+i}F^+_{i,r,u}(x,x).
\end{equation}
Then $G^{(n)}_{i,r,u}(x)$ is a Laurent polynomial supported in degrees
$[-r-i,0]$.  Consequently $(1+x)^kG^{(n)}_{i,r,u}(x)$ has degrees
only in $[-r-i,k]$ for $k\ge0$.
\end{lem}
\begin{proof}
The idea is that, for $j\ge0$, the tail $x^{2n+2-r}P_{j,r,u}(x)$ is
$p_{j,r,u}(x)$ minus its principal part, and the principal part is what
the full binomial series in \eqref{eq:pjmu-def} would contribute. After
multiplying by $(1+x)^{\wt u+n+r-1}$, the band and the tails therefore
combine into finite signed sums over $j$ whose dependence on the
binomial index is polynomial, and such sums resum to powers of $1+x$.

By \eqref{eq:pm-Pm-decomp}, the second term in
\eqref{eq:Fium-plus-diag} is
\[
\sum_{j\ge0}\binom ji x^{j-i}
\left(p_{j,r,u}(x)-\binom{-j-1}{r-1}x^{-j-r}\right).
\]
Using
\eqref{eq:p-from-Phi-r}, extend the binomial sum in
\eqref{eq:Phi-jru} to its full series.  Its full contribution is
\[
\binom{-j-1}{r-1}x^{-j-r}(1+x)^{\wt u+n+r-1},
\]
because the full $p$-series before differentiating is $x^{-j-1}$.
Thus, for each binomial-series index $\ell$, the retained contribution
has the indicator $j\ge\ell-2n-1$, whereas the subtracted full
contribution has the indicator $j\ge0$.  Combining these indicators
with the finite negative-$j$ range gives
\begin{equation}\label{eq:G-binomial}
\begin{aligned}
x^{i+r}(1+x)^{\wt u+n+r-1}F^+_{i,r,u}(x,x)
={}&\sum_{\ell\ge0}\binom{\wt u+n}{\ell}x^\ell
\sum_{s=0}^{r-1}\binom{-\wt u-n}{r-1-s}\\
&\quad\cdot(1+x)^s x^{r-1-s}
\sum_{j=\ell-2n-1}^{-1}\binom ji\binom{\ell-j-1}{s}.
\end{aligned}
\end{equation}
Here $\sum_{j=A}^{-1}=-\sum_{j=0}^{A-1}$ if $A>0$; the sum is
empty if $A=0$.  This is a coefficientwise identity: for fixed
$\ell$, the difference of the indicators leaves only finitely many
$j$.  Also $\ell+r-1-s\ge\ell$, so each coefficient of the right
side involves only finitely many $\ell$.

For fixed $i,s,n$, the signed endpoint sum in
\eqref{eq:G-binomial} is a polynomial in $\ell$ of degree at most
$i+s+1$.  Indeed, its summand is a polynomial in $j,\ell$ of total
degree at most $i+s$; a polynomial antidifference in $j$ has total
degree at most $i+s+1$, and is evaluated at two affine endpoints.
Write that polynomial as
$\sum_{q=0}^{i+s+1}c_{s,q}\binom\ell q$.  The formal identity
\[
\sum_{\ell\ge0}\binom{\wt u+n}{\ell}\binom\ell q x^\ell
=\binom{\wt u+n}{q}x^q(1+x)^{\wt u+n-q}
\]
holds for every integer value of $\wt u+n$.  Substitution in \eqref{eq:G-binomial} therefore gives
\begin{equation}\label{eq:G-finite}
\begin{aligned}
G^{(n)}_{i,r,u}(x)
={}&\sum_{s=0}^{r-1}\sum_{q=0}^{i+s+1}
\binom{-\wt u-n}{r-1-s}c_{s,q}\binom{\wt u+n}{q}\\
&\qquad\cdot
x^{-(i+1+s-q)}(1+x)^{i+1+s-q}.
\end{aligned}
\end{equation}
Every exponent $i+1+s-q$ lies between $0$ and $i+r$.
Each summand has degrees between $-i-r$ and $0$, proving the
claim.  Multiplication by the polynomial $(1+x)^k$ gives the
second assertion.
\end{proof}

The point of the normalization is that $G^{(n)}_{i,r,u}$ has no
positive powers of $x$.  It need not be an ordinary polynomial.
For example, when $n=1$, $r=1$, $i=0$, and $\wt u=1$,
\eqref{eq:Fium-plus-diag} and \eqref{eq:Phi-jru} give
\[
F^+_{0,1,u}(x,x)=\frac{3+x}{x(1+x)},
\qquad G^{(1)}_{0,1,u}(x)=3x^{-1}+1.
\]

\subsection{Contracted words and the shortening identity}

Compare the correction piece \eqref{eq:word-correction-piece} with a
product piece. Its fields are $Y_L(s^{(t+1)}_iw^{(t+2)},x)$ followed by
the $t$ derivative fields of the first $t$ letters. These are exactly
the fields of the product piece of a word with $t+1$ ordered inputs,
whose last input is the singular vector $s^{(t+1)}_iw^{(t+2)}$. Only the
scalar kernels differ, and Lemma~\ref{lem:G-support} shows that the
quotient of the two kernels is a Laurent polynomial. We first name the
shorter word.

Fix $0\le t\le N-2$ and $i\ge0$. The \emph{contraction of $w$ at
position $t+1$ with singular index $i$} is the displayed word
\begin{equation}\label{eq:contracted-word}
\begin{aligned}
y&:=s^{(1)}_{-r_1}\cdots s^{(t)}_{-r_t}\,v,
\qquad v:=s^{(t+1)}_iw^{(t+2)},\\
\text{that is,}\quad
y&=s^{(1)}_{-r_1}\cdots s^{(t)}_{-r_t}\,
s^{(t+1)}_{i}\,s^{(t+2)}_{-r_{t+2}}\cdots s^{(N)}_{-r_N}\mathbf1 .
\end{aligned}
\end{equation}
It is obtained from $w$ by replacing the mode $-r_{t+1}$ of the letter
$s^{(t+1)}$ by the nonnegative mode $i$. For $t=0$ we have $y=v$. We
regard $y$ as a word with the $t+1$ ordered homogeneous inputs
$s^{(1)},\ldots,s^{(t)},v$ and descendant orders $r_1,\ldots,r_t,1$,
since $v=v_{-1}\mathbf1$. Its product piece is
Definition~\ref{def:word-pieces} for this presentation:
\begin{equation}\label{eq:contracted-product-piece}
\begin{aligned}
(yR^n_{M,0}z)_{\mathrm p}
={}&\Res_x\frac{(1+x)^{\wt y+n}}{x^{M+2n+2}}\\
&\quad\cdot Y_L(v,x)\,Y_L(s^{(t)}_{-r_t}\mathbf1,x)\cdots
Y_L(s^{(1)}_{-r_1}\mathbf1,x)z\qquad(M\ge0),
\end{aligned}
\end{equation}
where $Y_L(v_{-1}\mathbf1,x)=Y_L(v,x)$ by
\eqref{eq:descendant-derivative-convention}. For $t=0$ this is
\eqref{eq:one-input-product-piece} with $y=v$ and $k=0$.

Since $\wt(a_jb)=\wt a+\wt b-j-1$ for homogeneous $a,b$,
\[
\wt\bigl(s^{(t+1)}_{-r_{t+1}}w^{(t+2)}\bigr)
-\wt\bigl(s^{(t+1)}_{i}w^{(t+2)}\bigr)
=(r_{t+1}-1)-(-i-1)=r_{t+1}+i,
\]
and the modes $s^{(1)}_{-r_1},\ldots,s^{(t)}_{-r_t}$ raise both weights by
the same amount. Hence
\begin{equation}\label{eq:contracted-weight}
\wt w-\wt y=r_{t+1}+i.
\end{equation}
With \eqref{eq:G-definition}, this gives the kernel identity
\begin{equation}\label{eq:kernel-normalization}
\begin{aligned}
(1+x)^{\wt w+n+k}F^+_{i,r_{t+1},s^{(t+1)}}(x,x)
&=(1+x)^{\wt y+n}(1+x)^{k}(1+x)^{r_{t+1}+i}F^+_{i,r_{t+1},s^{(t+1)}}(x,x)\\
&=(1+x)^{\wt y+n}(1+x)^{k}G^{(n)}_{i,r_{t+1},s^{(t+1)}}(x).
\end{aligned}
\end{equation}

\begin{prop}[Shortening identity]
\label{prop:middle-operator-convolution}
Let $0\le t\le N-2$, $i\ge0$, $m\ge k\ge0$, and $z\in V$, and let $y$
be the contracted word \eqref{eq:contracted-word}. Then, as an exact
identity in $V$,
\begin{equation}\label{eq:middle-operator-convolution}
(wR^n_{m,k}z)_{\mathrm m_t,i}
=\sum_{\ell=-r_{t+1}-i}^{k}
[x^\ell]\bigl((1+x)^kG^{(n)}_{i,r_{t+1},s^{(t+1)}}(x)\bigr)\,
(yR^n_{m-\ell,0}z)_{\mathrm p}.
\end{equation}
Every shifted index is admissible: $m-\ell\ge m-k\ge0$. If
$s^{(t+1)}_iw^{(t+2)}=0$, both sides are zero.
\end{prop}
\begin{proof}
Substitute \eqref{eq:kernel-normalization} into
\eqref{eq:word-correction-piece}. By Lemma~\ref{lem:G-support},
\[
(1+x)^kG^{(n)}_{i,r_{t+1},s^{(t+1)}}(x)
=\sum_{\ell=-r_{t+1}-i}^{k}c_\ell x^\ell,
\qquad
c_\ell:=[x^\ell]\bigl((1+x)^kG^{(n)}_{i,r_{t+1},s^{(t+1)}}(x)\bigr),
\]
a finite sum. Since $x^{\ell}x^{-m-2n-2}=x^{-(m-\ell)-2n-2}$, the
correction piece equals
\[
\sum_{\ell=-r_{t+1}-i}^{k}c_\ell\,
\Res_x\frac{(1+x)^{\wt y+n}}{x^{(m-\ell)+2n+2}}
Y_L(v,x)Y_L(s^{(t)}_{-r_t}\mathbf1,x)\cdots
Y_L(s^{(1)}_{-r_1}\mathbf1,x)z,
\]
with $v=s^{(t+1)}_iw^{(t+2)}$. By \eqref{eq:contracted-product-piece}
the residue in the summand indexed by $\ell$ is
$(yR^n_{m-\ell,0}z)_{\mathrm p}$.
\end{proof}

The shortening concerns the number of $Y_L$ factors, not the number of
original letters: the contracted input $v$ still contains its original
suffix letters and its singular first mode. The identity uses only the
homogeneity of the ordered inputs, so it applies to any word of the form
\eqref{eq:correction-word} in homogeneous letters, in particular to a
contracted word with the vector $v$ as its last letter.

\begin{cor}[Full fields and the first correction]
\label{prop:Rcomm-strip-vanish-main}
\label{cor:Y-comm-residue-in-sumOnuiv}
\label{cor:first-correction-arbitrary-length}
Let $m\ge k\ge0$, $z\in V$, $0\le t\le N-2$, and $i\ge0$, and put
$v=s^{(t+1)}_iw^{(t+2)}$.
\begin{enumerate}[label=\textup{(\roman*)}]
\item Replacing the leftmost field $Y_L(v,x)$ in
\eqref{eq:word-correction-piece} by the full field $Y(v,x)$ changes the
correction piece only by an element of $O_n^\circ(v,V)$:
\begin{equation}\label{eq:full-field-correction}
\begin{aligned}
&\Res_x\frac{(1+x)^{\wt w+n+k}}{x^{m+2n+2}}
F^+_{i,r_{t+1},s^{(t+1)}}(x,x)Y(v,x)\\
&\qquad\cdot Y_L(s^{(t)}_{-r_t}\mathbf1,x)\cdots
Y_L(s^{(1)}_{-r_1}\mathbf1,x)z
\;\equiv_{O_n^\circ(v,V)}\;(wR^n_{m,k}z)_{\mathrm m_t,i}.
\end{aligned}
\end{equation}
\item The first correction vanishes: for every $i\ge0$,
\[
(wR^n_{m,k}z)_{\mathrm m_0,i}=0\quad\text{in }V,
\qquad\text{hence}\qquad
(wR^n_{m,k}z)_{\mathrm m_0}=0.
\]
\item With the full field,
\[
\Res_x\frac{(1+x)^{\wt w+n+k}}{x^{m+2n+2}}
\sum_{i\ge0}F^+_{i,r_1,s^{(1)}}(x,x)Y(s^{(1)}_iw^{(2)},x)z
\in\sum_{i\ge0}O_n^\circ(s^{(1)}_iw^{(2)},V),
\]
and each fixed-$i$ summand lies in its own slice
$O_n^\circ(s^{(1)}_iw^{(2)},V)$.
\end{enumerate}
\end{cor}
\begin{proof}
(i) By Lemma~\ref{lem:Yprime-plus-product}\textup{(a)}, the vector
$Y_L(s^{(t)}_{-r_t}\mathbf1,x)\cdots Y_L(s^{(1)}_{-r_1}\mathbf1,x)z$
is a finite sum of terms $f(x)z'$ with $f(x)\in\C((x))$ and $z'\in V$;
for $t=0$ it is $z$. For each such $z'$, leftmost replacement
(Lemma~\ref{cor:left-replacement-YL}) gives
$Y(v,x)z'\equiv_{O_n^\circ(v,V)}Y_L(v,x)z'$. Multiplication by the
scalar series $f(x)$ and by the scalar kernel, and extraction of the
residue, preserve this congruence
(Definition~\ref{def:W-congruence}\textup{(3)}).

(ii) For $t=0$ the contracted word is $y=v$, a single input. By
Proposition~\ref{prop:middle-operator-convolution},
$(wR^n_{m,k}z)_{\mathrm m_0,i}$ is a finite linear combination of the
residues $(vR^n_{m-\ell,0}z)_{\mathrm p}$ with $m-\ell\ge0$, and each is
zero by \eqref{eq:one-input-product-piece}.

(iii) Combine (i) and (ii) with $t=0$, and sum over the finitely many
$i$ with $s^{(1)}_iw^{(2)}\ne0$.
\end{proof}

\subsection{Letter tracking and the termwise theorem}

From now on $S\subset V$ is a finite homogeneous set and the letters
$s^{(1)},\ldots,s^{(N)}$ of $w$ lie in $S$. Every word that occurs below
is a displayed vacuum word in letters of $S$, so whether its relations
lie in $O_n^\circ(N,S,V)^+$ can be read off from
Definition~\ref{def:OnN-SV}. We record slightly more, namely which
letters occur; the companion paper \cite{Part3} uses this information.

\begin{defn}[Residues retaining the original letters]
\label{def:letter-tracked-residues}
Relative to the displayed word $w$ in \eqref{eq:correction-word},
call a residue $w'R^n_{m',k'}z'$, with $m'\ge k'\ge0$ and $z'\in V$,
\emph{letter-tracked} if its displayed left-input word $w'$ has
one of the following forms:
\begin{enumerate}[label=\textup{(T\arabic*)}]
\item its letters form a proper sub-multiset of the letters of $w$;
\item it has all the letters of $w$, counted with multiplicity,
and a nonnegative mode before its last letter.
\end{enumerate}
The last mode of $w'$ is negative in both cases, as in
\eqref{eq:finite-length-vacuum-words}.  A vector is letter-tracked
if it is a finite sum of such residues.  Type~\textup{(T1)}
residues lie in $O_n^\circ(N-1,S,V)$ and type~\textup{(T2)}
residues lie in $O_n^\circ(N,S,V)^+$, by
Definition~\ref{def:OnN-SV}; hence every letter-tracked vector belongs
to $O_n^\circ(N,S,V)^+$.
\end{defn}

The contracted words \eqref{eq:contracted-word} have all the letters of
$w$ and the nonnegative mode $i$ at position $t+1\le N-1$, so their
residues have type~\textup{(T2)}. Contracting again produces words of
the same kind, with possibly several nonnegative or arbitrary modes
after the first contracted position. The next lemma handles all of
them at once.

\begin{lem}[Product pieces of contracted words]
\label{lem:contracted-products-tracked}
Let $1\le L\le N-1$, and let $v$ be a displayed word in the letters
$s^{(L)},\ldots,s^{(N)}$, in this order and with multiplicity, of the
form
\begin{equation}\label{eq:contracted-suffix}
v=s^{(L)}_{j_L}s^{(L+1)}_{j_{L+1}}\cdots s^{(N-1)}_{j_{N-1}}
s^{(N)}_{-r_N}\mathbf1,
\qquad j_L\ge0,\quad j_{L+1},\ldots,j_{N-1}\in\Z.
\end{equation}
Put $y:=s^{(1)}_{-r_1}\cdots s^{(L-1)}_{-r_{L-1}}v$, regarded as a word
with the $L$ ordered inputs $s^{(1)},\ldots,s^{(L-1)},v$ and descendant
orders $r_1,\ldots,r_{L-1},1$. Then for all $m'\ge k'\ge0$ and $z\in V$,
the product piece $(yR^n_{m',k'}z)_{\mathrm p}$ is letter-tracked
relative to $w$ in the sense of Definition~\ref{def:letter-tracked-residues}.
\end{lem}
\begin{proof}
We induct on $L$. If $L=1$, then $y=v$ is a single input and
$(vR^n_{m',k'}z)_{\mathrm p}=0$ by \eqref{eq:one-input-product-piece}.

Let $2\le L\le N-1$ and assume the claim for all smaller values of $L$.
Apply Lemma~\ref{lem:word-residue-split} to $y$, with letters
$s^{(1)},\ldots,s^{(L-1)},v$ and descendant orders
$r_1,\ldots,r_{L-1},1$; these play the roles of $s^{(1)},\ldots,s^{(N)}$
and $r_1,\ldots,r_N$ in \eqref{eq:correction-word}, with $N$ replaced by
$L$. The suffixes of $y$, playing the role of the $w^{(q)}$ in
\eqref{eq:correction-word}, are
\[
y^{(L)}:=v,\qquad
y^{(q)}:=s^{(q)}_{-r_q}\cdots s^{(L-1)}_{-r_{L-1}}v\quad(1\le q\le L-1),
\]
so \eqref{eq:word-residue-split} for $y$ reads
\begin{equation}\label{eq:contracted-split}
(yR^n_{m',k'}z)_{\mathrm p}
=yR^n_{m',k'}z
-\sum_{t=0}^{L-2}(yR^n_{m',k'}z)_{\mathrm m_t}
-e,\qquad
e\in U_y,
\end{equation}
where
\[
U_y:=\sum_{q=1}^{L-1}O_n^\circ(s^{(q)},V)+O_n^\circ(v,V)
+\sum_{t=0}^{L-2}\sum_{j\ge0}O_n^\circ\bigl(s^{(t+1)}_jy^{(t+2)},V\bigr)
\]
is the subspace \eqref{eq:word-split-modulus} for $y$. Its last summand,
for a given $t$, consists of the slices of the singular inputs
$s^{(t+1)}_jy^{(t+2)}$ of the correction pieces
$(yR^n_{m',k'}z)_{\mathrm m_t,j}$ in \eqref{eq:word-correction-piece}. We check that each term on the
right of \eqref{eq:contracted-split} is letter-tracked in the sense of
Definition~\ref{def:letter-tracked-residues}.

\emph{The full residue.} As a displayed vacuum word,
$y=s^{(1)}_{-r_1}\cdots s^{(L-1)}_{-r_{L-1}}s^{(L)}_{j_L}\cdots
s^{(N-1)}_{j_{N-1}}s^{(N)}_{-r_N}\mathbf1$ has exactly the letters of
$w$, the nonnegative mode $j_L$ at position $L\le N-1$, and last mode
$-r_N$. Hence $yR^n_{m',k'}z$ has type~\textup{(T2)}.

\emph{The subspace $U_y$.} The slice $O_n^\circ(s^{(q)},V)$ is spanned by
residues of the one-letter word $s^{(q)}_{-1}\mathbf1$, of
type~\textup{(T1)} since $N\ge2$. The word $v$ has the letters
$s^{(L)},\ldots,s^{(N)}$, a proper sub-multiset because $L\ge2$, so
$O_n^\circ(v,V)$ is of type~\textup{(T1)}. The singular input
$s^{(t+1)}_jy^{(t+2)}$ of the correction piece $\mathrm m_t$ of $y$ has
the letters $s^{(t+1)},\ldots,s^{(N)}$ and last mode $-r_N$. For
$t\ge1$ these form a proper sub-multiset of the letters of $w$, so its
slice has type~\textup{(T1)}. For $t=0$, the input of the first
correction of $y$, the word $s^{(1)}_jy^{(2)}$ has all the letters of
$w$ and the nonnegative first mode $j$ before its last letter, so its
slice has type~\textup{(T2)}.

\emph{The correction pieces.} Fix $0\le t\le L-2$ and $j\ge0$. For
$t=0$ the piece is zero by
Corollary~\ref{prop:Rcomm-strip-vanish-main}\textup{(ii)}, applied to
$y$; the following argument covers all $t$. By
Proposition~\ref{prop:middle-operator-convolution}, applied to $y$,
$(yR^n_{m',k'}z)_{\mathrm m_t,j}$ is a finite linear combination of
product pieces $(y'R^n_{m'-\ell,0}z)_{\mathrm p}$ with $m'-\ell\ge0$,
where
\[
y'=s^{(1)}_{-r_1}\cdots s^{(t)}_{-r_t}\,v',\qquad
v'=s^{(t+1)}_{j}\,s^{(t+2)}_{-r_{t+2}}\cdots
s^{(L-1)}_{-r_{L-1}}\,v
\]
is the contraction of $y$ at position $t+1$ (for $t=L-2$,
$v'=s^{(L-1)}_jv$). The word $v'$ has the form
\eqref{eq:contracted-suffix} with $L$ replaced by $t+1\le L-1$: its
letters are $s^{(t+1)},\ldots,s^{(N)}$ in order, its first mode $j$ is
nonnegative, and its last mode is $-r_N$. By the induction hypothesis
each $(y'R^n_{m'-\ell,0}z)_{\mathrm p}$ is letter-tracked, and summing
over the finitely many $j$ with $s^{(t+1)}_jy^{(t+2)}\ne0$ shows that
$(yR^n_{m',k'}z)_{\mathrm m_t}$ is letter-tracked.

Therefore every term on the right of \eqref{eq:contracted-split} is
letter-tracked, and so is $(yR^n_{m',k'}z)_{\mathrm p}$.
\end{proof}

\begin{thm}[Correction residues in the plus subspace]
\label{thm:correction-residues-plus}
\label{conj:finite-level-revised}\label{conj:correction-residues-plus}
Let $n\in\N$, let $S\subset V$ be a finite homogeneous set, and
let $w$ be the regular word \eqref{eq:correction-word} of length
$N\ge2$ with letters in $S$.  For $m\ge k\ge0$, $z\in V$, and
$0\le t\le N-2$, the full-field correction residue satisfies
\begin{equation}\label{eq:conj-termwise-correction-mod-plus}
\begin{aligned}
&\Res_x\frac{(1+x)^{\wt w+n+k}}{x^{m+2n+2}}
\sum_{i\ge0}F^+_{i,r_{t+1},s^{(t+1)}}(x,x)
Y(s^{(t+1)}_iw^{(t+2)},x)\\
&\qquad\cdot
Y_L(s^{(t)}_{-r_t}\mathbf1,x)\cdots
Y_L(s^{(1)}_{-r_1}\mathbf1,x)z
\in O_n^\circ(N,S,V)^+.
\end{aligned}
\end{equation}
For $t=0$ the trailing product is absent.  The assertion holds
separately for every fixed singular index $i$, and also with
$Y_L$ in place of the leftmost $Y$.

More precisely, each such residue and the difference
\begin{equation}\label{eq:tracked-product-error}
wR^n_{m,k}z-(wR^n_{m,k}z)_{\mathrm p}
\end{equation}
are letter-tracked relative to $w$
(Definition~\ref{def:letter-tracked-residues}).  Consequently,
\begin{equation}\label{eq:word-product-mod-plus}
wR^n_{m,k}z\equiv_{O_n^\circ(N,S,V)^+}
(wR^n_{m,k}z)_{\mathrm p}.
\end{equation}
\end{thm}
\begin{proof}
Fix $t$ and $i$, put $v=s^{(t+1)}_iw^{(t+2)}$, and let $y$ be the
contracted word \eqref{eq:contracted-word}.

\emph{The $Y_L$ correction pieces.} For $t=0$ these are zero by
Corollary~\ref{prop:Rcomm-strip-vanish-main}\textup{(ii)}. For every
$t$, by
Proposition~\ref{prop:middle-operator-convolution},
$(wR^n_{m,k}z)_{\mathrm m_t,i}$ is a finite linear combination of the
product pieces $(yR^n_{m-\ell,0}z)_{\mathrm p}$, $m-\ell\ge0$. The last
input $v$ of $y$ has the form \eqref{eq:contracted-suffix} with
$L=t+1\le N-1$, $j_{t+1}=i$, and $j_q=-r_q$ for $q>t+1$. By
Lemma~\ref{lem:contracted-products-tracked} these product pieces are
letter-tracked.

\emph{The full field.} By
Corollary~\ref{prop:Rcomm-strip-vanish-main}\textup{(i)}, replacing
$Y_L(v,x)$ by $Y(v,x)$ changes the residue by an element of
$O_n^\circ(v,V)$. The word $v$ has the letters
$s^{(t+1)},\ldots,s^{(N)}$ and last mode $-r_N$. For $t\ge1$ this is a
proper sub-multiset of the letters of $w$, so $O_n^\circ(v,V)$ has
type~\textup{(T1)}. For $t=0$ it has all the letters of $w$ and the
nonnegative first mode $i$ before its last letter (since $N\ge2$), so it
has type~\textup{(T2)}. Summing over the finitely many $i$ with $v\ne0$
proves \eqref{eq:conj-termwise-correction-mod-plus}, in the
letter-tracked form.

\emph{The difference \eqref{eq:tracked-product-error}.} The summands of
the subspace $U_w$ in \eqref{eq:word-split-modulus} are letter-tracked:
$O_n^\circ(s^{(q)},V)$ has type~\textup{(T1)}, and the slice of the
singular input $s^{(t+1)}_iw^{(t+2)}$ of $\mathrm m_t$ has
type~\textup{(T1)} for $t\ge1$ and type~\textup{(T2)} for $t=0$, as in
the previous paragraph.
By Lemma~\ref{lem:word-residue-split},
$wR^n_{m,k}z-(wR^n_{m,k}z)_{\mathrm p}$ is the sum of an element of
$U_w$ and the correction pieces $(wR^n_{m,k}z)_{\mathrm m_t}$, all of
which are letter-tracked. Every letter-tracked vector lies in
$O_n^\circ(N,S,V)^+$ (Definition~\ref{def:letter-tracked-residues}), which gives
\eqref{eq:word-product-mod-plus}.
\end{proof}

At level zero the pieces vanish outright.

\begin{lem}[Level zero]
\label{rem:level-zero-pieces}
Let $n=0$, $m\ge k\ge0$, and $z\in V$, and let $w$ be the word
\eqref{eq:correction-word} in arbitrary homogeneous letters. Then
\begin{equation}\label{eq:level-zero-pieces}
(wR^0_{m,k}z)_{\mathrm p}=0,
\qquad
(wR^0_{m,k}z)_{\mathrm m_t,i}=0
\quad(0\le t\le N-2,\ i\ge0).
\end{equation}
Consequently $wR^0_{m,k}z\in U_w$, where $U_w$ is the subspace
\eqref{eq:word-split-modulus}.
\end{lem}
\begin{proof}
At $n=0$ the cutoff is $-2n-1=-1$. By
\eqref{eq:descendant-derivative-convention} and \eqref{eq:p-from-Phi-r},
\[
Y_L(s^{(q)}_{-r_q}\mathbf1,x)
=\sum_{a\ge-1}s^{(q)}_a\,
(1+x)^{-(\wt s^{(q)}+r_q-1)}\Phi_{a,r_q,s^{(q)}}(x).
\]
Substituting into \eqref{eq:word-product-piece} and using
$\wt w=\sum_{q=1}^N(\wt s^{(q)}+r_q-1)$ from \eqref{eq:correction-word},
all powers of $1+x$ except $(1+x)^k$ cancel, and
\[
(wR^0_{m,k}z)_{\mathrm p}
=\sum_{a_1,\ldots,a_N\ge-1}
[x^{m+1}]\Bigl((1+x)^k\prod_{q=1}^N\Phi_{a_q,r_q,s^{(q)}}(x)\Bigr)\,
s^{(N)}_{a_N}\cdots s^{(1)}_{a_1}z,
\]
a finite sum. By Corollary~\ref{cor:Phi-Laurent-and-shifted-poly} with
$n=0$, each $\Phi_{a_q,r_q,s^{(q)}}(x)$ has no powers of $x$ above
$x^{0}$, so the product inside the brackets has no powers above $x^k$.
Since $m+1>k$, every coefficient is zero. This proves the first
equation, for every word in homogeneous letters. By
Proposition~\ref{prop:middle-operator-convolution}, each
$(wR^0_{m,k}z)_{\mathrm m_t,i}$ is a linear combination of product
pieces $(yR^0_{m-\ell,0}z)_{\mathrm p}$ of the contracted word $y$,
which vanish by the first equation applied to $y$. The last statement
follows from \eqref{eq:word-residue-split} in
Lemma~\ref{lem:word-residue-split}, since all pieces on its right side
vanish.
\end{proof}

\begin{cor}[Individual pieces are circle relations]
\label{cor:pieces-circle}
For every $n\in\N$, every individual correction piece
$(wR^n_{m,k}z)_{\mathrm m_t,i}$ and every product piece
$(wR^n_{m,k}z)_{\mathrm p}$ belongs to $O_n^\circ(V)$.
\end{cor}
\begin{proof}
By Proposition~\ref{prop:middle-operator-convolution}, a correction piece is a
linear combination of product pieces of contracted words, so it suffices to
treat product pieces. For a product piece, the full residue
$wR^n_{m,k}z$ and the subspace $U_w$ of \eqref{eq:word-split-modulus} lie in $O_n^\circ(V)$, so
\eqref{eq:word-residue-split} expresses $(wR^n_{m,k}z)_{\mathrm p}$ as an
element of $O_n^\circ(V)$ minus correction pieces. Induct on the number
$N$ of ordered inputs: each correction piece of $w$ is a combination of product
pieces of words with at most $N-1$ inputs, and for $N=1$ the product piece is
zero by \eqref{eq:one-input-product-piece}.
\end{proof}

\section{Quadratic relations for equal inputs}\label{sec:quadratic-reduction}

\subsection{The quadratic pair}\label{subsec:quadratic-split}
Let $n\ge1$ and let $u,v\in V$ be homogeneous. For the word $w=u_{-r}v$
($N=2$, $r_1=r$, $r_2=1$, $\wt w=\wt u+\wt v+r-1$) the subspace
\eqref{eq:word-split-modulus} is
\begin{equation}\label{eq:U-def}
U\;:=\;O_n^\circ(u,V)+O_n^\circ(v,V)+\sum_{i\ge0}O_n^\circ(u_i v,V),
\end{equation}
and the only correction piece is the first. By
Lemma~\ref{lem:word-residue-split} and
Corollary~\ref{prop:Rcomm-strip-vanish-main}\textup{(ii)},
\begin{equation}\label{eq:drop-comm-strip}
\begin{aligned}
(u_{-r}v)\,R^n_{m,k}z
&\;\equiv_{\,U\,}\;
\Bigl((u_{-r}v)R^n_{m,k}z\Bigr)_{\mathrm{p}}\\
&\;=\;\Res_x\frac{(1+x)^{\wt u+\wt v+r-1+n+k}}{x^{m+2n+2}}\,
Y_L(v,x)\,Y_L(u_{-r}\mathbf 1,x)\,z
\qquad(m\ge k\ge 0).
\end{aligned}
\end{equation}
By Lemma~\ref{lem:On2-cutoff-reduction}, modulo the length-one and singular
quadratic relations, the length-two relations of a pair are represented by
the regular residues of the ordered pair types $u_{-r}u$, $u_{-r}v$,
$v_{-r}v$, $r\ge1$. We treat one ordered pair at a time.

\begin{lem}[Expanding a two-iterate vacuum word against $R^n_{m,k}$]
\label{lem:two-iterate-word-Rmk-in-generators}
	Let $u,v\in V$ be homogeneous and let $z\in V$.  Fix $n\in\N$,
	$m\ge k\ge0$, $q\in\Z$, and $r\ge1$.  Then
	\begin{equation}\label{eq:two-iterate-word-Rmk-in-generators}
	\begin{aligned}
	&(u_qv_{-r}\mathbf1)R^n_{m,k}z\\
	&\quad=
	\sum_{s=1}^{r}\binom{q}{s-1}
	\sum_{h=0}^{r-s}
	\Biggl(
	\sum_{a=0}^{r-s-h}(-1)^a
	\binom{n+k+\wt u+\wt v-q+r-2}{a}\\
	&\qquad\qquad\qquad\qquad\cdot
	\binom{m+2n+r-s+1-a}{r-s-a}
	\binom{r-s-a}{h}
	\Biggr)
	(u_{q-s+1}v)R^n_{m+h,k}z.
	\end{aligned}
	\end{equation}
\end{lem}

\begin{proof}
	This is the $N=2$ case of Lemma~\ref{lem:Niterate-word-Rmk-in-generators}, with
	$u^{(1)}=u$, $u^{(2)}=v$, $q_1=q$, and $q_2=r$, followed by the
	changes of variables $s=j+1$ and $h=m'-m$.
\end{proof}

\begin{defn}\label{def:Qn}
The \emph{ordered-pair operator space} is
\begin{equation}\label{eq:intro-Q-def}
\mathcal Q_n((u,v)):=\Span_\C\bigl\{
z\longmapsto (u_qv_{-r}\mathbf1)R^n_{m,k}z+U:\
q\in\Z,\ r\ge1,\ m\ge k\ge0\bigr\}\subseteq\Hom(V,V/U).
\end{equation}
\end{defn}
In Lemma~\ref{lem:two-iterate-word-Rmk-in-generators}, if $q\ge0$ every
surviving input $u_{q-s+1}v$ is singular, so its residue lies in $U$; if
$q<0$ the surviving inputs are regular iterates. Hence
$\mathcal Q_n((u,v))$ is spanned by the maps
$z\mapsto(u_{-r}v)R^n_{m,k}z+U$, $r\ge1$, $m\ge k\ge0$.

\begin{prop}[General $(m,k)$ product coefficient expansion]\label{prop:prod-master-general-mk}
	With the product contribution \eqref{eq:drop-comm-strip}, for all $m\ge k\ge0$, $r\ge 1$,
	homogeneous $u,v\in V$, and $z\in V$, there exist coefficients
	\[
	C^{(n)}_{m,k}(r;a,b)\in\C
	\qquad(a\ge -2n-1,\ b\ge -2n-1)
	\]
	such that the \emph{product contribution} admits the mode expansion
	\begin{equation}\label{eq:prod-C-expansion-mk}
	\Bigl((u_{-r}v)R^n_{m,k}z\Bigr)_{\mathrm{p}}
	=
	\sum_{a\ge -2n-1}\ \sum_{b\ge -2n-1}
	C^{(n)}_{m,k}(r;a,b)\;v_a\,u_b\,z.
	\end{equation}
	Moreover the coefficients are given by the $\Phi$--coefficient extraction formula
	\begin{equation}\label{eq:Gamma-discrete2}
	C^{(n)}_{m,k}(r;a,b)
	=
	\bigl[x^{m+2n+1}\bigr]\Bigl((1+x)^{k-n}\,\Phi_{a,1,v}(x)\,\Phi_{b,r,u}(x)\Bigr).
	\end{equation}
	By Corollary~\ref{cor:Phi-Laurent-and-shifted-poly}, $\Phi_{a,1,v}(x)$ and
	$\Phi_{b,r,u}(x)$ are Laurent polynomials, so each coefficient is a finite sum.
\end{prop}

\begin{proof}
	By \eqref{eq:YL-pform-def} and \eqref{eq:descendant-derivative-convention},
	the two truncated fields in \eqref{eq:drop-comm-strip} are
	\[
	Y_L(v,x)=\sum_{a\ge -2n-1} p_{a,1,v}(x)\,v_a,
	\qquad
	Y_L(u_{-r}\mathbf1,x)=\sum_{b\ge -2n-1} p_{b,r,u}(x)\,u_b.
	\]
	Applied to $z$, both sums are finite, so the residue may be taken termwise; this gives
	\eqref{eq:prod-C-expansion-mk} with
	\[
	C^{(n)}_{m,k}(r;a,b)
	=
	\Res_x\;
	\frac{(1+x)^{\wt u+\wt v+r-1+n+k}}{x^{m+2n+2}}\;
	p_{a,1,v}(x)\,p_{b,r,u}(x).
	\]
	By \eqref{eq:p-from-Phi-r},
	$p_{a,1,v}(x)=(1+x)^{-(\wt v+n)}\Phi_{a,1,v}(x)$ and
	$p_{b,r,u}(x)=(1+x)^{-(\wt u+n+r-1)}\Phi_{b,r,u}(x)$. The weights cancel
	from the power of $1+x$, which becomes $(1+x)^{k-n}$, and this is
	\eqref{eq:Gamma-discrete2}.
\end{proof}

\subsection{Spanning families}
Consider the two triangular families
\begin{align}
\mathrm{(A)}&=
\left\{(u_{-r}v)R^n_{m,0}(\cdot):
n\le m\le2n-1,\ 1\le r\le2n-m\right\},\label{eq:A-strip}\\
\mathrm{(B)}&=
\left\{(u_{-r}v)R^n_{m,n}(\cdot):
n\le m\le2n-1,\ 1\le r\le2n-m\right\},\label{eq:B-strip}
\end{align}
each with $\binom{n+1}{2}$ members.

\begin{prop}[Spanning set for \(\mathcal Q_n((u,v))\)]
\label{prop:empirical-rank}
The images of \(\mathrm{(A)}\cup\mathrm{(B)}\) span \(\mathcal Q_n((u,v))\),
with reduction coefficients independent of $z$. Hence
\(\dim\mathcal Q_n((u,v))\le n(n+1)\).
\end{prop}

\begin{proof}
This is \cite[Proposition~4.9]{Part2}: the modulus $U$, the space
$\mathcal Q_n((u,v))$ and the families \textup{(A)} and \textup{(B)} are
those of \cite[(1.1), (1.2), (4.12), (4.13)]{Part2}. The proof there
shows that the product coefficient arrays of \textup{(A)}$\cup$\textup{(B)}
form a basis of the universal coefficient space
\cite[Proposition~4.8]{Part2}, and then passes from product pieces to full
residues modulo $U$ by \eqref{eq:drop-comm-strip}.
\end{proof}

\subsection{The specialization \texorpdfstring{$u=v$}{u = v}}
\label{subsec:equal-input-specialization}
We now specialize the ordered pair to \((u,u)\).  In this case the two
length-one summands of \(U\) coincide, so throughout this subsection
the specialization of \eqref{eq:U-def} is
\[
U=O_n^\circ(u,V)+\sum_{j\ge0}O_n^\circ(u_j u,V).
\]

The reduction comes from interchanging the two modes in the vacuum word.  The
following triangular form is obtained by applying
Lemma~\ref{lem:two-iterate-word-Rmk-in-generators} with \(q=-1\) and \(v=u\).

\begin{lem}[Interchanging the two modes]
\label{lem:equal-input-mode-interchange}
Let \(m\ge k\ge0\) and \(r\ge1\).  Then
\begin{equation}\label{eq:equal-input-swapped-expansion}
\begin{aligned}
&\bigl(u_{-1}u_{-r}\mathbf1\bigr)R^n_{m,k}(\cdot)\\
&\qquad=(-1)^{r-1}(u_{-r}u)R^n_{m,k}(\cdot)\\
&\qquad\quad+\sum_{s=1}^{r-1}\sum_{h=0}^{r-s}
(-1)^{s-1}
\Biggl(
\sum_{a=0}^{r-s-h}(-1)^a
\binom{n+k+2\wt u+r-1}{a}\\
&\hspace{38mm}\cdot
\binom{m+2n+r-s+1-a}{r-s-a}
\binom{r-s-a}{h}
\Biggr)(u_{-s}u)R^n_{m+h,k}(\cdot).
\end{aligned}
\end{equation}
In particular, every term in the sum has \(s<r\) and satisfies
\[
(m+h)+s\le m+r.
\]
\end{lem}

\begin{proof}
Apply Lemma~\ref{lem:two-iterate-word-Rmk-in-generators} with \(q=-1\)
and \(v=u\).  Since \(\binom{-1}{s-1}=(-1)^{s-1}\), its displayed
coefficient is exactly the coefficient in
\eqref{eq:equal-input-swapped-expansion}.  The only term with \(s=r\)
has \(h=0\), and its coefficient is \((-1)^{r-1}\).  All remaining terms
have \(s<r\), and the summation range gives
\((m+h)+s\le m+r\).
\end{proof}

For example, the first nontrivial case is
\begin{equation}\label{eq:equal-input-r2-example}
\begin{aligned}
\bigl(u_{-1}u_{-2}\mathbf1\bigr)R^n_{m,k}(\cdot)
={}&-(u_{-2}u)R^n_{m,k}(\cdot)\\
& +(m+n-k-2\wt u+1)(u_{-1}u)R^n_{m,k}(\cdot)\\
& +(m+2n+2)(u_{-1}u)R^n_{m+1,k}(\cdot).
\end{aligned}
\end{equation}

\begin{prop}[Odd-mode spanning sets when \(u=v\)]
\label{prop:equal-input-odd-spanning}
For homogeneous \(u\in V\), the following two families span
\(\mathcal Q_n((u,u))\):
\begin{align}
\mathrm{(A)}_{\mathrm{odd}}
&:=\left\{
(u_{-r}u)R^n_{m,0}(\cdot):
n\le m\le2n-1,\quad
1\le r\le2n-m,\quad r\ \text{odd}
\right\},
\label{eq:A-odd-strip}\\
\mathrm{(B)}_{\mathrm{odd}}
&:=\left\{
(u_{-r}u)R^n_{m,n}(\cdot):
n\le m\le2n-1,\quad
1\le r\le2n-m,\quad r\ \text{odd}
\right\}.
\label{eq:B-odd-strip}
\end{align}
Each family has
\[
\left\lfloor\frac{(n+1)^2}{4}\right\rfloor
\]
members.  Consequently,
\begin{equation}\label{eq:equal-input-dimension-upper-bound}
\dim\mathcal Q_n((u,u))
\le
2\left\lfloor\frac{(n+1)^2}{4}\right\rfloor.
\end{equation}
\end{prop}

\begin{proof}
The mode commutator formula gives
\[
u_{-r}u_{-1}\mathbf1-u_{-1}u_{-r}\mathbf1
=[u_{-r},u_{-1}]\mathbf1
=\sum_{j\ge0}\binom{-r}{j}
(u_j u)_{-r-j-1}\mathbf1.
\]
Every state on the right is a vacuum descendant of a singular iterate
\(u_j u\).  Corollary~\ref{lem:descendant-circle-subspace-inclusion} therefore
shows that, after applying any \(R^n_{m,k}\), its value lies in \(U\).  Hence
\begin{equation}\label{eq:equal-input-commute-mod-U}
(u_{-r}u)R^n_{m,k}(\cdot)
\equiv_U
\bigl(u_{-1}u_{-r}\mathbf1\bigr)R^n_{m,k}(\cdot).
\end{equation}
Combining this congruence with
\eqref{eq:equal-input-swapped-expansion} gives
\begin{equation}\label{eq:equal-input-parity-reduction}
\begin{aligned}
&\bigl(1-(-1)^{r-1}\bigr)(u_{-r}u)R^n_{m,k}(\cdot)\\
&\qquad\equiv_U
\sum_{s=1}^{r-1}\sum_{h=0}^{r-s}
(-1)^{s-1}
\Biggl(
\sum_{a=0}^{r-s-h}(-1)^a
\binom{n+k+2\wt u+r-1}{a}\\
&\hspace{38mm}\cdot
\binom{m+2n+r-s+1-a}{r-s-a}
\binom{r-s-a}{h}
\Biggr)(u_{-s}u)R^n_{m+h,k}(\cdot).
\end{aligned}
\end{equation}
If \(r\) is even, the coefficient on the left is \(2\).  Thus every
even-\(r\) term is a linear combination, modulo \(U\), of terms with smaller
descendant order \(s<r\).

Suppose now that \(n\le m\le2n-1\) and \(m+r\le2n\).  Every term on the
right of \eqref{eq:equal-input-parity-reduction} satisfies
\[
m+h\ge n,
\qquad
(m+h)+s\le m+r\le2n,
\]
so it is again a member of the same family \(\mathrm{(A)}\) or \(\mathrm{(B)}\).
Induction on \(r\) therefore reduces family \(\mathrm{(A)}\) to
\(\mathrm{(A)}_{\mathrm{odd}}\), and family \(\mathrm{(B)}\) to
\(\mathrm{(B)}_{\mathrm{odd}}\).  Proposition~\ref{prop:empirical-rank}
then proves the spanning statement.

At fixed \(m\), there are \(\lceil(2n-m)/2\rceil\) odd
integers between \(1\) and \(2n-m\).  Hence each reduced family has
\[
\sum_{m=n}^{2n-1}\left\lceil\frac{2n-m}{2}\right\rceil
=\left\lfloor\frac{(n+1)^2}{4}\right\rfloor
\]
members, proving \eqref{eq:equal-input-dimension-upper-bound}.
\end{proof}

\section{Auxiliary degrees after enlarging the generating set}\label{sec:every-V}

Definition~\ref{def:auxiliary-degree} concerns a prescribed set $S$, and by
Remark~\ref{rem:auxiliary-degree-Li} it can fail only when $S$ contains
vectors of negative weight. In this section we show that every vertex
operator algebra with a finite strong generating set has a finite set
satisfying Definition~\ref{def:auxiliary-degree}, with
$d(s)=\max(\wt s,1)$ (Theorem~\ref{thm:always}). We give a reduced choice
of such a set, which exists for every $V$ and is finite exactly when $V$ is
strongly finitely generated (Theorem~\ref{thm:every-V}). Assuming
Conjecture~\ref{conj:finite-length-zhu-relation}, which is proved in
\cite[Theorem~4.2]{Part3}, this gives a finite-length statement for every
finite homogeneous strong generating set
(Corollary~\ref{cor:finite-length-every-T}).
Theorem~\ref{thm:nodegree} shows that the hypothesis depends on the set,
not only on the weights.

Throughout, $V=\bigoplus_{m\in\Z}V_m$ with $\dim V_m<\infty$ and $V_m=0$
for $m\ll0$. A \emph{word} in a set $S$ of homogeneous vectors is a vector
$t^{(1)}_{-r_1}\cdots t^{(\ell)}_{-r_\ell}\mathbf1$ with $\ell\ge0$,
$t^{(\mu)}\in S$ and $r_\mu\ge1$; for $\ell=0$ it is $\mathbf1$. For
homogeneous $a$ and $r\ge1$, the \emph{contribution} of the mode $a_{-r}$
is $\wt a+r-1$, so the weight of a word is the sum of the contributions of
its modes. We use the standard identities, valid for homogeneous $a,h$,
$k\in\N$ and $p,q\in\Z$ \cite[Chs.~3--4]{LL}:
\begin{gather}
a_{-k-1}\mathbf1=\tfrac1{k!}L(-1)^ka,\qquad
\Bigl(\tfrac1{k!}L(-1)^ka\Bigr)_p=(-1)^k\binom{p}{k}a_{p-k},
\label{eq:ev-derivative}\\
[a_p,h_q]=\sum_{i\ge0}\binom{p}{i}(a_ih)_{p+q-i},\label{eq:ev-commutator}\\
(a_qh)_p=\sum_{i\ge0}(-1)^i\binom{q}{i}\Bigl(a_{q-i}h_{p+i}-(-1)^qh_{q+p-i}a_i\Bigr),
\label{eq:ev-iterate}\\
h_pa=\sum_{i\ge0}(-1)^{p+i+1}\tfrac1{i!}L(-1)^i\bigl(a_{p+i}h\bigr),
\label{eq:ev-skew}
\end{gather}
where \eqref{eq:ev-iterate} is a finite sum on each vector.

\subsection{Existence}

\begin{lem}\label{lem:ev-deep}
Let $a\in V$ be homogeneous with $\wt a\le0$, put $p=2-\wt a$ and
$h=a_{-p}\mathbf1\in V_1$, and let $r\ge p$. Then
\[
a_{-r}=\binom{r-1}{p-1}^{-1}h_{-(r-p+1)}.
\]
\end{lem}

\begin{proof}
By \eqref{eq:ev-derivative} with $k=p-1$,
\[
h=\tfrac1{(p-1)!}L(-1)^{p-1}a,\qquad
h_{-q}=(-1)^{p-1}\binom{-q}{p-1}a_{-q-p+1}\quad(q\ge1).
\]
By
$\binom{-t-1}{s}=(-1)^s\binom{t+s}{s}$ with $t=q-1$, $s=p-1$, this is
$h_{-q}=\binom{q+p-2}{p-1}a_{-q-p+1}$. Put $q=r-p+1\ge1$; then
$\binom{r-1}{p-1}\ne0$ since $r-1\ge p-1\ge0$.
\end{proof}

\begin{nota}\label{nota:ev-band}
For an integer $M\ge1$ put $V_{\le M}=\bigoplus_{m\le M}V_m$ and
$\mathcal H_M=\bigoplus_{m=1}^MV_m$, and let $\mathcal K_M$ be the span of
the words in the homogeneous vectors of $\mathcal H_M$. Both $\mathcal K_M$
and $V_{\le M}$ are spanned by homogeneous vectors.
\end{nota}

\begin{prop}\label{prop:band}
Let $S_0$ be a finite homogeneous strong generating set of $V$ and
$M\ge\max(1,\max_{t\in S_0}\wt t)$. Then $V=\mathcal K_M+V_{\le M}$. In
particular $V_m\subseteq\mathcal K_M$ for every $m>M$.
\end{prop}

\begin{proof}
Put $\mathcal T=\mathcal K_M+V_{\le M}$. All vectors below are homogeneous.

\emph{Step A: $L(-1)\mathcal T\subseteq\mathcal T$.} On $\mathcal K_M$ use
$[L(-1),h_{-p}]=p\,h_{-p-1}$ and $L(-1)\mathbf1=0$. If $u\in V_{\le M-1}$
then $L(-1)u\in V_{\le M}$; if $u\in V_M\subseteq\mathcal H_M$ then
$L(-1)u=u_{-2}\mathbf1\in\mathcal K_M$.

\emph{Step B: $h_{-p}\mathcal T\subseteq\mathcal T$ for $h\in\mathcal H_M$
and $p\ge1$.} On $\mathcal K_M$ this is the definition. If $u\in V_m$ with
$1\le m\le M$, then $h_{-p}u=h_{-p}u_{-1}\mathbf1\in\mathcal K_M$. Let
$u\in V_m$ with $m\le0$. By \eqref{eq:ev-skew} and Step~A it suffices that
$u_nh\in\mathcal T$ for all $n\in\Z$. Now $\wt(u_nh)=\wt u+\wt h-n-1$. If
this is at most $M$, then $u_nh\in V_{\le M}$. Otherwise $\wt h\le M$ gives
$\wt u-n-1>0$, so $n=-r$ with $r\ge2-\wt u$, and Lemma~\ref{lem:ev-deep}
gives $u_{-r}h=c\,h'_{-q}h_{-1}\mathbf1\in\mathcal K_M$ for some
$c\in\C$, $h'\in V_1$ and $q\ge1$.

\emph{Step C: $a_{-r}\mathcal K_M\subseteq\mathcal T$ for $a\in V_{\le M}$
and $r\ge1$.} If $\wt a\ge1$ this is Step~B. Let $\wt a\le0$. We induct on
the length $s$ of the word, for all such $a$ and $r$ simultaneously. For
$s=0$: if $r\ge2-\wt a$, Lemma~\ref{lem:ev-deep} gives
$a_{-r}\mathbf1\in\mathcal K_M$; otherwise
$\wt(a_{-r}\mathbf1)=\wt a+r-1\le0$. For $s\ge1$ write the word as $h_{-p}z$
with $z$ a word of length $s-1$. By \eqref{eq:ev-commutator},
\[
a_{-r}h_{-p}z=h_{-p}\bigl(a_{-r}z\bigr)
+\sum_{i\ge0}\binom{-r}{i}\bigl(a_ih\bigr)_{-r-p-i}z .
\]
By induction $a_{-r}z\in\mathcal T$, so the first term lies in
$\mathcal T$ by Step~B. Each $a_ih$ has weight $\wt a+\wt h-i-1\le M-1$; if
$\wt(a_ih)\le0$ the induction applies, and if $\wt(a_ih)\ge1$ then
$a_ih\in\mathcal H_M$ and $(a_ih)_{-r-p-i}z\in\mathcal K_M$.

\emph{Step D: $t_{-r}\mathcal T\subseteq\mathcal T$ for $t\in S_0$ and
$r\ge1$.} Since $\wt t\le M$, Step~C covers $\mathcal K_M$. Let
$u\in V_{\le M}$. If $\wt t\ge1$ use Step~B. If $\wt t\le0$ and
$r\ge2-\wt t$, Lemma~\ref{lem:ev-deep} and Step~B apply. If $\wt t\le0$
and $r\le1-\wt t$, then $\wt(t_{-r}u)=\wt t+r-1+\wt u\le\wt u\le M$.

Since $\mathbf1\in\mathcal T$, Step~D and strong generation give
$V=\mathcal T$. The weight-$m$ part for $m>M$ is $V_m\subseteq\mathcal K_M$.
\end{proof}

\begin{thm}\label{thm:always}
Let $S_0$ be a finite homogeneous strong generating set of $V$ and
$M\ge\max(1,\max_{t\in S_0}\wt t)$. Let $S\subseteq V_{\le M}$ be a finite
set of homogeneous vectors with $V_{\le M}\subseteq\C\mathbf1+\Span S$, for
instance a homogeneous basis of a graded complement of $\C\mathbf1$ in
$V_{\le M}$, and put $d(s)=\max(\wt s,1)$. Then $S$ strongly generates $V$
and satisfies Definition~\ref{def:auxiliary-degree}.
\end{thm}

\begin{proof}
Since $S$ is homogeneous,
$V_m\subseteq\delta_{m,0}\C\mathbf1+\Span(S\cap V_m)$ for $m\le M$. In
particular every homogeneous vector of $\mathcal H_M$ is a combination of
elements of $S$ of the same weight, so every word in $\mathcal H_M$ is a
combination of words in $S$ of the same weight. With $s=s_{-1}\mathbf1$ and
Proposition~\ref{prop:band}, $S$ strongly generates $V$.

Let $a,b\in S$, $j\ge0$, and $w=\wt a+\wt b-j-1=\wt(a_jb)$. Since $d\ge1$
and $d\ge\wt$, we have $d(a)+d(b)-1\ge\max(1,\wt a+\wt b-1)\ge\max(1,w)$.

If $w\le M$, then $a_jb$ is a combination of $\mathbf1$ (if $w=0$) and of
single letters $t=t_{-1}\mathbf1$ with $t\in S$, $\wt t=w$, and
$d(t)=\max(w,1)\le d(a)+d(b)-1$.

If $w>M$, then $a_jb\in\mathcal K_M$ by Proposition~\ref{prop:band}, so it is
a combination of words in $S$ of weight $w$ whose letters have weights in
$[1,M]$, where $d=\wt$. For such a word
$\sum_\mu d(t^{(\mu)})=w-\sum_\mu(r_\mu-1)\le w\le d(a)+d(b)-1$.

In both cases every summand has the weight $w$ of $a_jb$, which gives
\eqref{eq:auxiliary-degree-expansion} and \eqref{eq:auxiliary-degree-drop}.
\end{proof}

\subsection{A reduced generating set, and every \texorpdfstring{$V$}{V}}

A nonempty word is \emph{positive} if every mode in it has contribution at
least $1$. Every nonempty suffix of a positive word is a positive word of
positive weight.

\begin{defn}\label{def:reduced}
Let $B$ be a homogeneous basis of a graded complement of $\C\mathbf1$ in
$V_{\le0}$. For $m\ge1$, define finite sets $G_m\subset V_m$ inductively:
$G_m$ is a set of vectors whose images form a basis of the quotient of
$V_m$ by the span of the positive words of weight $m$ with letters in
$B\cup\bigcup_{k<m}G_k$. Put $G=\bigcup_{m\ge1}G_m$ and $S=B\cup G$.
\end{defn}

A letter $g\in G_m$ is the positive word $g_{-1}\mathbf1$, of contribution
$m$. By induction on $m$, every vector of positive weight is a combination
of positive words in $S$. With $d=\max(\wt,1)$, every positive word
satisfies
\begin{equation}\label{eq:positive-word-degree}
\sum_\mu d(t^{(\mu)})\le\sum_\mu\bigl(\wt t^{(\mu)}+r_\mu-1\bigr)
=\wt\bigl(t^{(1)}_{-r_1}\cdots t^{(\ell)}_{-r_\ell}\mathbf1\bigr),
\end{equation}
because $d(t)=\wt t\le\wt t+r-1$ if $\wt t\ge1$, and
$d(t)=1\le\wt t+r-1$ if $\wt t\le0$.

\begin{thm}\label{thm:sharp}
Let $S_0$ be a finite homogeneous strong generating set of $V$ and
$M\ge\max(1,\max_{t\in S_0}\wt t)$. Then, for $S=B\cup G$ as in
Definition~\ref{def:reduced} and $d(s)=\max(\wt s,1)$:
\begin{enumerate}[label=\textup{(\alph*)}]
\item $G_m=\emptyset$ for all $m>M$, so $S$ is finite;
\item $S$ strongly generates $V$ and satisfies Definition~\ref{def:auxiliary-degree}.
\end{enumerate}
\end{thm}

\begin{proof}[Proof of \textup{(b)} from \textup{(a)}]
$V_{\le0}$ is spanned by $\mathbf1$ and the letters of $B$, and positive
weights are spanned by positive words in $S$; so $S$ strongly generates.
Let $a,b\in S$, $j\ge0$, $w=\wt a+\wt b-j-1$. If $w\ge1$, expand $a_jb$ in
positive words of weight $w$; by \eqref{eq:positive-word-degree} their
degree is at most $w\le\wt a+\wt b-1\le d(a)+d(b)-1$. If $w\le0$, then
$a_jb$ is a combination of $\mathbf1$ and single letters of $B$ of weight
$w$, of degree at most $1\le d(a)+d(b)-1$.
\end{proof}

\begin{proof}[Proof of \textup{(a)}]
Let $\mathcal X$ be the span of the positive words with letters in
$B\cup\bigcup_{k\le M}G_k$. It suffices to show $V_m\subseteq\mathcal X$ for
all $m\ge1$; then $G_m=\emptyset$ for $m>M$ by induction on $m$. For
$1\le m\le M$ this holds by construction. Put
$\mathcal T'=\mathcal X+V_{\le0}$; both summands are spanned by homogeneous
vectors, and the part of $\mathcal T'$ of positive weight is $\mathcal X$.
Also $L(-1)\mathcal T'\subseteq\mathcal T'$: on $\mathcal X$,
$[L(-1),t_{-r}]=r\,t_{-r-1}$ raises contributions; for $u\in V_{\le0}$,
either $L(-1)u\in V_{\le0}$, or $\wt u=0$ and $L(-1)u=u_{-2}\mathbf1$, a
combination of the positive words $b_{-2}\mathbf1$, $b\in B$.

Fix $m>M$ and assume $V_k\subseteq\mathcal T'$ for all $k<m$; this holds
for $m=M+1$.

\emph{Claim A.} If $h\in\mathcal H_M$ and $u\in V_{\le0}$ are homogeneous,
$p\ge1$ and $\wt(h_{-p}u)=m$, then $h_{-p}u\in\mathcal X$. Apply
\eqref{eq:ev-skew} with $(h,a,p)$ replaced by $(h,u,-p)$. For $i\ge1$,
$u_{-p+i}h$ has weight $m-i<m$, so it lies in $\mathcal T'$, and
$L(-1)^i(u_{-p+i}h)\in\mathcal T'$ has weight $m\ge1$, so it lies in
$\mathcal X$. For $i=0$, the mode $u_{-p}$ has contribution
$m-\wt h\ge1$, since $\wt h\le M<m$, and $h\in\mathcal X$; so
$u_{-p}h\in\mathcal X$, the component of $u$ along $\mathbf1$ contributing
$\mathbf1_{-p}h=0$ as $p\ge2$ there.

\emph{Claim B.} If $h\in\mathcal H_M$ and $z\in V$ are homogeneous, $p\ge1$
and $\wt(h_{-p}z)=m$, then $h_{-p}z\in\mathcal X$. We induct on $\wt h$. The
mode $h_{-p}$ has contribution at least $1$, so $\wt z<m$ and
$z\in\mathcal T'$. If $\wt z\le0$, use Claim~A. Let $\wt z\ge1$, so
$z\in\mathcal X$. Since $h\in\mathcal X$, we may take $h$ to be a positive
word of weight $\wt h$, and write $h=x_{-s}y$ with $x$ a letter, the
contribution of $x_{-s}$ at least $1$, and $y$ either $\mathbf1$ or a
positive word of weight less than $\wt h$.

If $y=\mathbf1$, then by \eqref{eq:ev-derivative}
$h_{-p}=\binom{s+p-2}{s-1}x_{-s-p+1}$, a mode of contribution at least $1$,
and $h_{-p}z\in\mathcal X$.

If $y\ne\mathbf1$, then by \eqref{eq:ev-iterate}
\[
h_{-p}z=\sum_{i\ge0}(-1)^i\binom{-s}{i}\Bigl[x_{-s-i}\bigl(y_{-p+i}z\bigr)
-(-1)^{s}y_{-s-p-i}\bigl(x_iz\bigr)\Bigr].
\]
In the second kind of term $y\in\mathcal H_M$, $\wt y<\wt h$ and the total
weight is $m$, so the induction applies. In the first, put
$z'=y_{-p+i}z$. The mode $x_{-s-i}$ has contribution at least $1$, so
$\wt z'<m$ and $z'\in\mathcal T'$. If $\wt z'\ge1$ then $z'\in\mathcal X$
and $x_{-s-i}z'\in\mathcal X$. If $\wt z'\le0$ use Claim~A: directly when
$\wt x\ge1$, since then $x\in\mathcal H_M$; and when $\wt x\le0$ after
rewriting $x_{-s-i}$ by Lemma~\ref{lem:ev-deep} as a multiple of $h'_{-q}$
with $h'\in V_1\subseteq\mathcal H_M$.

\emph{Conclusion.} By Proposition~\ref{prop:band},
$V_m\subseteq\mathcal K_M$, and a word in $\mathcal H_M$ of weight $m$ has
the form $h_{-p}z$ with $h\in\mathcal H_M$ and $z$ homogeneous. Claim~B
gives $V_m\subseteq\mathcal X$.
\end{proof}

Definition~\ref{def:reduced} uses no generating set, so it applies to every
$V$ as above.

\begin{thm}\label{thm:every-V}
Let $V$ be a vertex operator algebra, with the conventions above, let
$B$, $G_m$, $S$ be as in Definition~\ref{def:reduced}, and
$d(s)=\max(\wt s,1)$.
\begin{enumerate}[label=\textup{(\alph*)}]
\item $B$ and each $G_m$ are finite, $S$ strongly generates $V$, and every
$a_jb$, $a,b\in S$, $j\ge0$, has an expansion
\eqref{eq:auxiliary-degree-expansion} satisfying
\eqref{eq:auxiliary-degree-drop}. So $S$ satisfies
Definition~\ref{def:auxiliary-degree}, except possibly that $S$ is
infinite.
\item The following are equivalent:
\begin{enumerate}[label=\textup{(\roman*)}]
\item $V$ has a finite strong generating set;
\item $V$ has a finite homogeneous strong generating set;
\item $G_m=\emptyset$ for all large $m$, that is, $S$ is finite;
\item some finite set satisfies Definition~\ref{def:auxiliary-degree};
\item $V_{\le M}$ strongly generates $V$ for some $M\ge1$.
\end{enumerate}
\end{enumerate}
\end{thm}

\begin{proof}
(a) $B$ is finite since $\dim V_{\le0}<\infty$, and $|G_m|\le\dim V_m$. The
proof of Theorem~\ref{thm:sharp}(b) from (a) uses only that $V_{\le0}$ is
spanned by $\mathbf1$ and $B$, that positive weights are spanned by positive
words in $S$, and \eqref{eq:positive-word-degree}; finiteness of $S$ is not
used.

(b) (i)$\Rightarrow$(ii): replace each generator by its homogeneous
components; a word in the generators is a combination of words in the
components. (ii)$\Rightarrow$(iii) is Theorem~\ref{thm:sharp}(a).
(iii)$\Rightarrow$(iv) is (a). (iv)$\Rightarrow$(i) is clear.
(ii)$\Rightarrow$(v): by Proposition~\ref{prop:band},
$V=\mathcal K_M+V_{\le M}$, and every vector of $\mathcal K_M+V_{\le M}$
is a combination of words in $V_{\le M}$. (v)$\Rightarrow$(i): a word with
letters in $V_{\le M}$ is a combination of words in a basis of the
finite-dimensional space $V_{\le M}$.
\end{proof}

\begin{Exa}[Finiteness can fail]\label{exa:not-finite}
Fix $c\in\C$, let $U=V^{\mathrm{Vir}}(c,0)$, and let
$W=\bigoplus_{h\ge2}L(c,h)$, the sum over integers $h$, with $v_h$ the
highest weight vector of $L(c,h)$. Then $W$ is a $U$-module, and $V=U\oplus W$ with
\[
Y\bigl((a,u),x\bigr)(b,v)=\bigl(Y(a,x)b,\ Y_W(a,x)v+e^{xL(-1)}Y_W(b,-x)u\bigr)
\]
is the square-zero extension of $U$ by $W$ with $\Psi=0$ in
\cite[Section~3, (3.2)]{HuangCoh}, a grading-restricted vertex algebra in
which $W$ is an ideal with $W_kW=0$. Since
$Y((\omega,0),x)(b,v)=(Y(\omega,x)b,Y_W(\omega,x)v)$, the vector
$(\omega,0)$ is a conformal vector of central charge $c$, and $V$ is a
vertex operator algebra.
Here $\dim V_m<\infty$, since only $h\le m$ contribute, and $V_{<0}=0$.
Let $T$ be a finite set of homogeneous vectors, and $N\ge2$ larger than
every weight in $T$; let $\pi_N$ be the projection onto $L(c,N)$. Then
$\pi_N$ vanishes on every word in $T$, by induction on the length: if
$t=(a,u)\in T$ and $z=(b,v)$ with $\pi_Nv=0$, the $W$-part of $t_{-r}z$ is
$a_{-r}v$ plus coefficients of $e^{xL(-1)}Y_W(b,-x)u$; now
$\pi_N(a_{-r}v)=a_{-r}\pi_Nv=0$, and $u$ lies in
$\bigoplus_{h<N}L(c,h)$, which is stable under $U$ and $L(-1)$. Hence
$v_N$ is not reached, $T$ does not strongly generate, and by
Theorem~\ref{thm:every-V}(b) $V$ has no finite strong generating set.
Taking $N=m$ and $T=\bigcup_{k<m}G_k$ (here $B=\emptyset$) shows
$G_m\ne\emptyset$ for every $m\ge2$.
\end{Exa}

\subsection{Finite length for every generating set}

\begin{cor}\label{cor:finite-length-every-T}
Let $n\ge1$ and assume that
Conjecture~\ref{conj:finite-length-zhu-relation} holds at level $n$. Let
$T$ be a finite homogeneous strong generating set of $V$, let
$M\ge\max(1,\max_{t\in T}\wt t)$, and let $S''\subseteq V_{\le M}$ be a
finite set of homogeneous vectors such that $T\subseteq S''$,
$V_{\le M}\subseteq\C\mathbf1+\Span S''$, and each $s\in S''$ is a
combination of nonempty words in $T$ of weight $\wt s$ with at most $L$
letters. Such $S''$ and $L$ exist. Then
\[
O_n^\circ(V)=O_n^\circ\bigl(L(n+1),T,V\bigr).
\]
\end{cor}

\begin{proof}
Existence: since $T$ strongly generates, each $V_m$ lies in
$\delta_{m,0}\C\mathbf1$ plus the span of the nonempty words in $T$ of
weight $m$; for each $m\le M$ choose finitely many such words spanning
$V_m$ modulo $\C\mathbf1$, and add $T$.

By Theorem~\ref{thm:always}, with $S_0=T$ and $S=S''$, the set $S''$ is a
finite homogeneous strong generating set satisfying
Definition~\ref{def:auxiliary-degree}, so
$O_n^\circ(V)=O_n^\circ(n+1,S'',V)$ by the assumption. By
Definition~\ref{def:OnN-SV} the latter is spanned by the $wR^n_{m,k}z$ with
$w=s^{(1)}_{-m_1}\cdots s^{(r)}_{-m_r}\mathbf1$, $1\le r\le n+1$,
$s^{(j)}\in S''$, $m_1,\dots,m_{r-1}\in\Z$, $m_r\ge1$. By
\eqref{eq:Rmk-def}, $wR^n_{m,k}z$ is linear in $w$ among vectors of one
weight. So it suffices to write $w$ as a combination of vectors in
$\mathcal P_{\le L(n+1)}(T)$ of weight $\wt w$.

Let $s\in S''$ and $p\in\Z$. Write $s$ as a combination of nonempty words
in $T$ of weight $\wt s$ with at most $L$ letters. For such a word
$t_{-q}y$, with $t\in T$ and $y$ a word, \eqref{eq:ev-iterate} gives
\[
(t_{-q}y)_p=\sum_{i\ge0}(-1)^i\binom{-q}{i}
\Bigl(t_{-q-i}\,y_{p+i}-(-1)^{q}\,y_{-q+p-i}\,t_i\Bigr),
\]
a finite sum on each vector, with $\mathbf1_k=\delta_{k,-1}\mathrm{Id}$
when $y=\mathbf1$. By induction on the length, $s_p$ acts on each vector as
a finite combination of mode strings
$t^{(1)}_{p_1}\cdots t^{(\ell)}_{p_\ell}$ with $1\le\ell\le L$,
$t^{(\mu)}\in T$ and $p_\mu\in\Z$, each raising the weight by
$\wt s-p-1$. Applying this to the letters of $w$ from right to left writes
$w$ as a combination of strings with between $1$ and $L(n+1)$ letters from
$T$, applied to $\mathbf1$, each of weight $\wt w$. A string whose last mode
is nonnegative vanishes on $\mathbf1$, so the remaining strings lie in
$\mathcal P_{\le L(n+1)}(T)$. The reverse inclusion is
Definition~\ref{def:OnN-SV}.
\end{proof}

Conjecture~\ref{conj:finite-length-zhu-relation} is proved in
\cite[Theorem~4.2]{Part3}. When $T$ itself satisfies
Definition~\ref{def:auxiliary-degree} one may take $S''=T$ and $L=1$, and
the corollary is the conjecture itself. The next
example shows that the hypothesis can fail for a generating set while it
holds for another set with the same number of elements and the same
weights.

\subsection{A strong generating set with no auxiliary degree}

Let $M(1)$ be the rank-one Heisenberg vertex operator algebra with
generator $\beta$, $\beta_1\beta=2\mathbf1$. Let $V_{\Z\alpha}$ be the
lattice vertex operator algebra with $(\alpha,\alpha)=2$, with
$H=\alpha_{-1}\mathbf1$, $E=e^\alpha$, $F=e^{-\alpha}$, the cocycle chosen
so that $E_1F=\mathbf1$, and the conformal vector
$\frac14H_{-1}H-H_{-2}\mathbf1$. Since
$-(H_{-2}\mathbf1)_1=-(L(-1)H)_1=H_0$, the weight of $e^{m\alpha}$ is
$m^2+2m$, so $\wt(H,E,F)=(1,3,-1)$; the central charge is $1-12\cdot2=-23$.
The nonzero singular products among $H,E,F$ are
\begin{equation}\label{eq:shifted-lattice-products}
\begin{gathered}
H_1H=2\mathbf1,\quad H_0E=2E,\quad H_0F=-2F,\quad E_0H=-2E,\quad F_0H=2F,\\
E_0F=H,\quad E_1F=\mathbf1,\quad F_0E=-H,\quad F_1E=\mathbf1,
\end{gathered}
\end{equation}
from $Y(e^{\alpha},x)e^{-\alpha}=x^{-2}(\mathbf1+xH+\cdots)$,
$Y(e^{\pm\alpha},x)e^{\pm\alpha}\in x^2V_{\Z\alpha}[[x]]$ and
\eqref{eq:ev-skew}. Let $V_{\Z\tilde\alpha}$ be a second copy with the
standard conformal vector and letters $\widetilde H,\widetilde E,\widetilde F$,
all of weight $1$. Put
\[
V=M(1)\otimes V_{\Z\alpha}\otimes V_{\Z\tilde\alpha},\qquad c=1-23+1=-21,
\]
and, in tensor notation, $\beta'=\beta+\beta\otimes F\otimes\widetilde H$,
of weight $1$. Grade $V$ by the $\beta$-number (the number of
$\beta$-oscillators), by the charge $c_1$ (eigenvalue of $\frac12H_0$) and
by the charge $c_2$ (eigenvalue of $\frac12\widetilde H_0$).

\begin{thm}\label{thm:nodegree}
The set $S_1=\{\beta',H,E,F,\widetilde H,\widetilde E,\widetilde F\}$ is a
finite homogeneous strong generating set of $V$, and no
$d:S_1\to\Z_{\ge0}$ satisfies Definition~\ref{def:auxiliary-degree}. The
set $S_0=\{\beta,H,E,F,\widetilde H,\widetilde E,\widetilde F\}$ satisfies
it with $d\equiv1$.
\end{thm}

\begin{proof}
\emph{$S_0$.} The sets $\{\beta\}$, $\{H,E,F\}$ and
$\{\widetilde H,\widetilde E,\widetilde F\}$ strongly generate the three
factors, and modes of different factors commute, so $S_0$ strongly
generates $V$. The nonzero singular products of letters of $S_0$ are
\eqref{eq:shifted-lattice-products}, the same for the tilde letters, and
$\beta_1\beta=2\mathbf1$. All outputs are single letters or $\mathbf1$, so
$d\equiv1$ works.

\emph{Strong generation by $S_1$.} Let $\mathcal T$ be the span of the
words in $S_1$. A vector of charge $c_1$ has weight at least $c_1^2+2c_1$,
since the other two factors have nonnegative weights; so for fixed weight
$m$ only finitely many charges occur. Take a word in $S_0$ of weight $m$ and
charge $c_1$, and replace each $\beta_{-r}$ by $\beta'_{-r}$. The
difference is a combination of vectors of weight $m$ and charge less than
$c_1$, since $\beta\otimes F\otimes\widetilde H$ has charge $-1$ and the
weight of $\beta$. By induction on $c_1$, from the lowest charge occurring
in weight $m$, $V_m\subseteq\mathcal T$.

\emph{No degree.} Since $Y(\beta,x)\mathbf1$ and $Y(F,x)\mathbf1$ are
regular and $Y(\widetilde H,x)\widetilde E=2x^{-1}\widetilde E+\cdots$, the
coefficient of $x^{-1}$ gives
\begin{equation}\label{eq:nodegree-product}
\beta'_0\widetilde E=2\,\beta\otimes F\otimes\widetilde E,
\end{equation}
of weight $1$; the term from $\beta$ alone vanishes. Let $\pi$ be the
projection onto $\beta$-number $1$, $c_1=-1$, $c_2=1$. Let $w$ be a word
in $S_1$ of weight $1$ with $\pi(w)\ne0$. Then $w$ contains $\beta'$, since
the other letters act trivially on $M(1)$; it contains $\widetilde E$, the
only letter of positive $c_2$; and it contains $F$, since otherwise all its
letters have weight at least $1$, so each mode has contribution at least
$1$ and $w$ has a single letter. Hence
\[
\sum_\mu d(t^{(\mu)})\ge d(\beta')+d(\widetilde E)+d(F)>d(\beta')+d(\widetilde E)-1 .
\]
So $\pi$ kills $\mathbf1$ and every word allowed by
\eqref{eq:auxiliary-degree-drop} in an expansion
\eqref{eq:auxiliary-degree-expansion} of $\beta'_0\widetilde E$, whose
summands all have weight $1$. But $\pi$ fixes the nonzero vector
\eqref{eq:nodegree-product}; this holds for every $d$ and every expansion.
\end{proof}

The sets $S_0$ and $S_1$ have the same size and weights, and differ in one
letter by a vector of the same weight. Assuming
Conjecture~\ref{conj:finite-length-zhu-relation},
Corollary~\ref{cor:finite-length-every-T} still gives $O_n^\circ(V)=O_n^\circ(L(n+1),S_1,V)$ for some $L$; whether
$L=1$ is possible here is open.

\section{Concluding remarks}\label{sec:conclusion}
The correction theorem reduces every relation of a regular word of length
$N$, modulo $O_n^\circ(N,S,V)^+$, to the product piece built from truncated
fields, at every level and for any finite homogeneous $S$. The companion
paper \cite{Part3} uses this reduction and its letter tracking to analyze
the product pieces of all lengths, to prove
$O_n^\circ(N,S,V)^+=O_n^\circ(N,S,V)$ for $N\ge n+2$, and to prove
Conjecture~\ref{conj:finite-length-zhu-relation} for $n\ge1$. Assuming
that conjecture, Corollary~\ref{cor:finite-length-every-T} shows that every finite homogeneous strong
generating set $T$ gives $O_n^\circ(V)=O_n^\circ(L(n+1),T,V)$ for some $L$.
Whether $L=1$ is always possible, in particular for the set $S_1$ of
Theorem~\ref{thm:nodegree}, which admits no auxiliary degree, remains
open.

\section*{Acknowledgments}
The author thanks Katrina Barron for discussions.

\section*{Code availability}
Exact-arithmetic Python scripts (standard library only) that check selected
identities over finite ranges are available as ancillary files with
arXiv:2610.19501 and arXiv:2610.35527; see \texttt{anc/README.txt} there.
They check the change-of-generators formulas of
Section~\ref{zhu-algebra-definition-section}, the series $p_{j,u}$ and their
derivatives, the recursion of Remark~\ref{rem:AB-comparison}, the normalized
diagonal kernel of Lemma~\ref{lem:G-support}, the vanishing of the first
correction, and the sharpness computations cited in the introduction. The proofs
do not depend on these computations.

\section*{Declaration of generative AI and AI-assisted technologies in the manuscript preparation process}
During the preparation of this work the author used ChatGPT (OpenAI) and Claude (Anthropic) in order to assist with drafting and revising the manuscript, including its mathematical exposition, and to check identities by exact computer calculation. After using these tools, the author reviewed and edited the content as needed and takes full responsibility for the content of the published article.
\begingroup
\raggedright

\endgroup
\end{document}